\documentclass[10pt]{amsart}
\usepackage{amssymb}
\usepackage{booktabs}
\usepackage{array}
\usepackage{tabularx}
\usepackage{url}
\usepackage{upquote}
\usepackage[hidelinks,unicode]{hyperref}
\hypersetup{pdftitle={Size and counting bounds for Giuga's primality conjecture},
  pdfauthor={José María Grau and Raúl Sánchez Galán},
  pdfkeywords={Giuga's conjecture, Giuga numbers, Carmichael numbers, dense divisors, auxiliary polynomials, counting functions}}
\DeclareUrlCommand\fn{\urlstyle{tt}}

\newtheorem{theorem}{Theorem}
\newtheorem{lemma}{Lemma}
\newtheorem{proposition}{Proposition}
\newtheorem{corollary}{Corollary}
\theoremstyle{remark}
\newtheorem{remark}{Remark}

\newcommand{\ind}{\mathbf{1}}
\newcommand{\supp}{\operatorname{supp}}
\DeclareMathOperator{\lcm}{lcm}
\newcommand{\LL}{\mathcal L}
\newcolumntype{L}[1]{>{\raggedright\arraybackslash}p{#1}}
\newcolumntype{Y}{>{\raggedright\arraybackslash}X}
\allowdisplaybreaks[1]
\begin{document}

\title[Giuga's primality conjecture]{Size and counting bounds for\\ Giuga's primality conjecture}

\author{Jos\'e Mar\'ia Grau}
\address{Departamento de Matem\'aticas, Universidad de Oviedo, 33007 Oviedo, Spain}
\email{grau@uniovi.es}

\author{Ra\'ul S\'anchez Gal\'an}
\address{4i Intelligent Insights, 41092 Sevilla, Spain}
\email{r.sanchez@4i.ai}

\subjclass[2020]{Primary 11A41; Secondary 11Y11, 11N25}
\keywords{Giuga's conjecture, Giuga numbers, Carmichael numbers, dense divisors,
auxiliary polynomials, counting functions}

\begin{abstract}
Every composite counterexample to Giuga's primality conjecture exceeds
\(5\cdot10^{65319}\), has a prime divisor greater than \(721{,}282\),
and exceeds \(1.3\cdot10^{235698}\) if \(146{,}965\) does not divide it.
The size certificate uses a positive homogeneous form to bound the common
divisor of three auxiliary polynomial values. We also prove that the number
of composite integers \(n\le x\) with \(p^2\mid n-p\) for every prime divisor \(p\) of \(n\)
is \(O(\sqrt x)\). Put
\(\mathcal L=\exp(\log x\,\log\log\log x/\log\log x)\).
For fixed \(c,\beta\ge0\) and \(1\le B\le\mathcal L^\beta\), at most
\(B^{7/2}\sqrt{x}\mathcal L^{-1/2+o(1)}\) composite integers \(n\le x\)
satisfy \(\sum_{a=1}^{n-1}a^{j(n-1)}\equiv\mu\pmod n\) for some integers
\(1\le j\le\mathcal L^c\) and \(0<|\mu|\le B\).
\end{abstract}

\maketitle

\section{Introduction}\label{sec:intro}
Giuga~\cite{Giuga} asked whether the congruence
\begin{equation}\label{eq:giuga}
 \sum_{a=1}^{n-1}a^{n-1}\equiv-1\pmod n
\end{equation}
characterizes the primes among the integers \(n>1\). A \emph{counterexample}
is a composite \(n\) satisfying \eqref{eq:giuga}. For a prime \(p\mid n\),
split the sum into \(n/p\) complete blocks of residues modulo \(p\),
counting the zero term at \(a=n\). The power sum over one block is
\(-1\) modulo \(p\) if \(p-1\mid n-1\), and \(0\) otherwise. Hence
\eqref{eq:giuga} holds modulo \(p\) exactly when
\begin{equation}\label{eq:local}
 n\equiv p\pmod{p^2},\qquad p-1\mid n-1 .
\end{equation}
The first condition forces \(n\) to be squarefree, so a composite \(n\)
satisfies \eqref{eq:giuga} if and only if \eqref{eq:local} holds for every
prime \(p\mid n\). The Lean~4 project in~\cite{GSZenodo} proves the size and
prime-divisor bounds of Theorems~\ref{thm:size}--\ref{thm:large} directly
from~\eqref{eq:giuga}, including their finite certificate checks.

Following~\cite{BBBG} and the OEIS~\cite{OEIS}, we call a composite \(n\)
with \(n\equiv p\pmod{p^2}\) for every prime \(p\mid n\) a \emph{Giuga
number}. In~\cite{LPS} the same integers are called \emph{weak Giuga
numbers}, and the term ``Giuga number'' is reserved for a counterexample.
Every Giuga number in our sense satisfies
\begin{equation}\label{eq:value}
 v=\sum_{p\mid n}\frac1p-\frac1n\in\mathbb Z_{>0},
\end{equation}
since \(\sum_{p\mid n}n/p-1\) is positive and divisible by each prime
\(p\mid n\). For a counterexample the second condition in \eqref{eq:local}
gives \(\lambda(n)=\lcm_{p\mid n}(p-1)\mid n-1\), where \(\lambda\) is the
Carmichael function. Thus a counterexample is a Carmichael number, it is
odd, and its prime factors form a \emph{normal} set, meaning that
\(p\nmid q-1\) for distinct members \(p,q\). We write \(\omega(m)\) for the
number of distinct prime divisors of \(m\).

For a positive integer \(g\) and an integer \(\mu\), let
\(\mathcal G_g(x;\mu)\) consist of composite \(n\le x\) with
\(\sum_{a=1}^{n-1}a^{g(n-1)}\equiv\mu\pmod n\). Write
\(\mathcal G_g(x)=\mathcal G_g(x;-1)\), \(G_g(x)=|\mathcal G_g(x)|\),
and let \(W(x)\) count Giuga numbers up to \(x\).
The estimates \(G_1(x)\ll\sqrt x/(\log x)^2\) and \(W(x)\ll x^{2/3}\)
are recorded in~\cite{LPS}. The first improves the bound in~\cite{Tipu}.
For large \(x\), set
\[
 \LL(x)=\exp\!\left(\frac{\log x\,\log\log\log x}{\log\log x}\right).
\]

\begin{theorem}\label{thm:count}
One has \(W(x)\ll\sqrt{x}\). Fix \(c,\beta\ge0\), and let \(H(x)\ge1\)
satisfy \(\log H(x)=o(\log x\,\log\log\log x)\). Uniformly for
\(1\le B\le\LL(x)^\beta\) and integers \(1\le h\le H(x)\),
\[
 \left|\bigcup_{0<|\mu|\le B}\
       \bigcup_{1\le j\le\LL(x)^c}\mathcal G_{hj}(x;\mu)\right|
 \le B^{7/2}\sqrt x\,\LL(x)^{-1/2+o(1)} .
\]
\end{theorem}

Thus the full saving \(\LL^{-1/2+o(1)}\) holds throughout any window
\(B=\LL^{o(1)}\), for example \(B=\exp(\sqrt{\log x})\).
Even \(B=\LL^{1/14}\) gives a count at most \(\sqrt{x}\LL^{-1/4+o(1)}\).
The exclusion of zero is necessary. For \(4\mid n\), pairing
\(a\) with \(n-a\) in the odd power \(n-1\) leaves only
\((n/2)^{n-1}\equiv0\pmod n\). Thus \(\mathcal G_1(x;0)\) already
contains \(\lfloor x/4\rfloor\) integers. The proof recovers \(n\) from the residue \(\mu\), a divisor \(d\mid n\),
and a divisor of \(\lambda(d)\).

For \(h=j=1\) and \(\mu=-1\), the saving in Theorem~\ref{thm:count}
and square-root bounds for both signed weak congruences appear
in~\cite[Theorems~1.2--1.3]{Hexagon}. Here both the exponent and the residue
vary in a single count.

In~\cite{BMS} a search over normal prime sets raised the earlier
bounds~\cite{Bedocchi,BBBG} to \(19{,}908\) digits. Weights on incompatible
pairs give \(40{,}748\) digits and \(8{,}138\) prime divisors~\cite{Hughes}.
A related bound is \(40{,}731\) digits~\cite{BG}. The \(40{,}750\)-digit
example in~\cite{Hughes} passes the relaxed tests but has
\(n/5\equiv2\pmod5\), violating~\eqref{eq:local}.

The argument for the \(43{,}751\)-digit bound in~\cite{Hexagon} uses
\(n/p\equiv1\pmod p\). In its final case these cofactor congruences
constrain \(n/G\) for a reference product \(G\) of compatible primes.
Euclidean division in a two-dimensional lattice excludes all fractions
of the required size~\cite[Lemma~3.2 and Section~4]{Hexagon}. The preprint
also reports that every counterexample has a prime divisor exceeding \(475{,}000\).
No proof here uses a result of~\cite{BG}, \cite{Hexagon}, or~\cite{Hughes}.
We directly check every edge price and every numerical certificate used in our proofs.

For each of our polynomial tables, the two conditions in~\eqref{eq:local}
force prescribed prime powers to divide every value \(F(n)\).
Contributions from distinct modulus primes multiply. An upper bound for
the common divisor when \(n\le X\) excludes combinations of prime factors
whose prescribed product is too large. Combining these restrictions
with~\eqref{eq:value} and edge prices as in~\cite{Hughes} gives the following bounds.

\begin{theorem}\label{thm:size}
Every counterexample satisfies \(n>5\cdot10^{65319}\).
\end{theorem}

Put \(A=146{,}965=5\cdot7\cdot13\cdot17\cdot19\).

\begin{theorem}\label{thm:below}
Every counterexample with \(n\le1.3\cdot10^{235698}\) satisfies
\[
 A\mid n,\qquad 1584\mid\lambda(n),\qquad 23\mid n\lambda(n).
\]
If moreover \(n\le10^{79900}\), then \(59\mid n\).
\end{theorem}

\begin{theorem}\label{thm:large}
Every counterexample has a prime divisor greater than \(721{,}282\). At
least \(5{,}227\) of its prime divisors exceed \(100{,}000\), at least
\(2{,}783\) exceed \(200{,}000\), and at least \(465\) exceed
\(300{,}000\).
\end{theorem}

Thus a counterexample has at least \(65{,}320\) decimal digits, and at
least \(235{,}699\) if \(A\nmid n\). Below \(1.3\cdot10^{235698}\),
Theorem~\ref{thm:below} and \eqref{eq:local} place \(n\) in one residue
class modulo \(1584A^2\), given in~(\ref{eq:exceptionalclass}).
In the case \(A\mid n\), the polynomial tables first give \(n>10^{65285}\).
Two positive homogeneous forms then tighten the common-divisor bounds by
\(1{,}727\) and \(1{,}729\) bits, yielding Theorem~\ref{thm:size}
(Remark~\ref{rem:forms}).

Lean also proves \(W(x)\ll\sqrt x\) in Theorem~\ref{thm:count}
and \(\omega(\lambda(n))>10^6\) for \(n\equiv3\pmod4\) in
Theorem~\ref{thm:structure}. The \hyperref[sec:lean]{verification summary}
gives the Lean declarations and identifies the numerical estimates supplied
to the proofs of the other prime-divisor bounds in Theorem~\ref{thm:structure}.

\subsection*{Structure of the proofs}
Section~\ref{sec:counting} treats the count for \(\mu=-1\).
Sections~\ref{sec:edgeweights}--\ref{sec:projective} derive~\eqref{eq:dual},
illustrate it with two linear polynomials and apply it to the small prime
factors. Table~\ref{tab:map} identifies each certificate.
Section~\ref{sec:prime-main} proves the prime-divisor bounds.
The \hyperref[sec:supplement]{supplement} gives the case tables, the uniform counting argument in Section~\ref{sec:window},
and the application of~\cite{Larsen} in Section~\ref{sec:passing}.

\begin{table}[p]
\caption{The cases in the proofs of Theorems~\ref{thm:size}--\ref{thm:large}.
A case is given by its prefix, the set of prime factors below \(17\),
together with any fixed or excluded divisibility; \(A=146{,}965\). A bound
proved under the trial assumption \(n\le X\) that exceeds \(\log_{10}X\)
gives \(n>X\). Data files are in \texttt{supplement/digits}; a table such
as \texttt{case\_5\_7\_00} consists of a rules file \texttt{.txt} and a
forms file \texttt{.hex}, and cutoffs and multipliers are in the
\texttt{.json} files. Scripts: V~\texttt{verify.py},
SF~\texttt{verify\_small\_factors.py},
SR~\texttt{verify\_size\_refinement.py},
SC~\texttt{verify\_short\_forms.py}, P~\texttt{verify\_projective.py},
C~\texttt{verify\_cap.py}.}
\label{tab:map}
\centering
\footnotesize
\renewcommand{\arraystretch}{1.12}
\setlength{\tabcolsep}{3pt}
\begin{tabularx}{\textwidth}{@{}L{2.3cm}YL{1.3cm}L{1.72cm}>{\scriptsize\raggedright\arraybackslash}p{3.12cm}l@{}}
\toprule
Case & Method & Trial value & Bound & \footnotesize Data & Script\\
\midrule
\multicolumn{6}{@{}l}{\emph{Theorems~\ref{thm:size} and~\ref{thm:below}: lower bounds for \(\log_{10}n\)}}\\[2pt]
12 prefixes\textsuperscript{a} & graph bound alone & none
 & \(271{,}994\) & \fn{certificate.json} & V\\
\(\{7,11,13\}\) & 1 linear table & \(10^{235000}\)
 & \(242{,}696\)\textsuperscript{b} & \fn{case_7_11_13_00} & V\\
\(\{5,7\}\) & 9 linear tables & \(10^{235000}\)
 & \(236{,}028\) & \fn{case_5_7_00}--\fn{08} & V\\
\(\{5,7\}\) & same tables, new bases & \(10^{235696}\)
 & \(235{,}696.84\) & \fn{linear_range.json} & SR\\
\(\{5,7\}\) & short combinations & \(10^{235698}\)
 & \(235{,}698.32\)\textsuperscript{c} & \fn{short_forms.json} & SC\\
\(\{5,7,13\}\), \(17\nmid n\) & 3 linear tables & \(10^{235000}\)
 & \(236{,}401\)\textsuperscript{b} & \fn{branch_no17_00}--\fn{02} & SF\\
\(\{5,7,13,17\}\), \(19\nmid n\) & 2 linear tables & \(10^{235000}\)
 & \(243{,}543\)\textsuperscript{b} & \fn{branch_no19_00}--\fn{01} & SF\\
\(A\mid n\), \(11\nmid\lambda(n)\) & graph bound alone & none
 & \(419{,}565\) & \fn{small_factors.json} & SF\\
\(A\mid n\), \(23\nmid n\lambda(n)\) & graph bound alone & none
 & \(286{,}837\) & \fn{small_factors.json} & SF\\
\(A\mid n\) & 8 degree-ten and 18 linear tables & \(10^{65285}\)
 & \(65{,}287.76\) & \fn{size_refinement.json} & SR\\
\(A\mid n\) & homogeneous forms for 2 tables, the other 24 tables & \(5\cdot10^{65319}\)
 & \(\log_2(n/X)>0.020\) & \fn{projective_height_00.json}, \fn{_01.json} & P\\
\(A\mid n\), \(59\nmid n\) & unused weight at \(59\) & \(10^{79900}\)
 & contradiction & \fn{forced_progressions.json} & P\\[3pt]
\multicolumn{6}{@{}l}{\emph{Theorem~\ref{thm:large}}}\\[2pt]
all \(p\mid n\) at most \(721{,}282\); 14 prefixes & graph bound alone & none
 & \(\sum_{p\mid n}1/p<0.98447\) & none & C\\
all \(p\mid n\) at most \(721{,}282\); prefix \(\{5,7,13\}\) & 1 degree-ten and 9 linear tables, normalized
 & \(n\ge10^{65253}\) & \(\sum_{p\mid n}1/p<0.999995\) & \fn{prime_cap.json} & C\\
prime factors above \(10^5\), \(2\cdot10^5\), \(3\cdot10^5\) & graph bound alone, 15 prefixes & none
 & at least \(5{,}227\), \(2{,}783\), \(465\) & none & C\\
\bottomrule
\end{tabularx}

\medskip
\begin{minipage}{\textwidth}\footnotesize
\textsuperscript{a}\,All prefixes except \(\{5,7\}\), \(\{7,11,13\}\) and
\(\{5,7,13\}\); the weakest is \(\{11,13\}\) (Table~\ref{tab:prefix}).
\textsuperscript{b}\,Extends to \(n\le1.3\cdot10^{235698}\), since raising
the trial exponent by \(u\) lowers the bound by less than \(u\)
(Section~\ref{sec:longer}).
\textsuperscript{c}\,Valid up to \(1.3\cdot10^{235698}\)
(Section~\ref{sec:longer}).
\end{minipage}
\end{table}

\section{Counting Giuga numbers and counterexamples}\label{sec:counting}
List the prime divisors of a Giuga number \(n\) as \(p_1<\cdots<p_k\), and
put \(P_0=1\) and \(P_i=p_1\cdots p_i\).

\begin{lemma}\label{lem:densediv}
For \(0\le i<k\) one has \(p_{i+1}<(k-i)P_i\). In every \(P_i\)
the ratio of any two consecutive positive divisors is at most \(k\).
Consequently, for \(1\le t\le P_i\) there is a divisor of \(P_i\)
in \([t,kt]\).
\end{lemma}
\begin{proof}
The difference
\[
 v-\sum_{j\le i}\frac1{p_j}
   =\sum_{j>i}\frac1{p_j}-\frac1n
\]
is positive and has denominator dividing \(P_i\). It is therefore at least
\(1/P_i\), and it is less than \((k-i)/p_{i+1}\). For the divisor
assertion, cover \([1,kP_i]\) by the intervals \([b,kb]\) with
\(b\mid P_i\). This holds for \(P_0=1\). On adjoining \(p_{i+1}\), the old
cover and its dilate by \(p_{i+1}\) overlap, since \(p_{i+1}<kP_i\), and
their union covers \([1,kP_{i+1}]\). This bounds the gaps between
consecutive divisors, and the least divisor that is at least \(t\) proves
the final assertion.
\end{proof}

In the terminology of~\cite{Saias}, every \(P_i\) has \(k\)-dense
divisors. For each squarefree \(b\mid n\), the conditions
\(n\equiv p\pmod{p^2}\) for \(p\mid b\) determine a single residue class
of \(n\) modulo \(b^2\).

\begin{proof}[Proof of the bound for \(W(x)\) in Theorem~\ref{thm:count}]
Let \(J(n)=\max_{0\le i<k}p_{i+1}/P_i\). The covering argument in
Lemma~\ref{lem:densediv}, with \(J(n)\) in place of \(k\), shows that
each initial product has successive divisor ratios at most \(J(n)\).
Consider \(x/2<n\le x\) and \(U\le J(n)<2U\), with \(U\) a power of two.
Choose \(q=p_{i+1}\) attaining the maximum. The reciprocal identity gives
\[
 \sum_{\substack{p\mid n\\p\ge q}}\frac{q}{p}>\frac{q}{P_i}\ge U.
\]
Write \(I_j=[2^j,2^{j+1})\), and choose \(j\) with \(q\in I_j\).
For \(p\in I_{j+r}\) one has \(q/p\le2^{1-r}\). Since these bounds sum
to four over \(r\ge0\), some \(I_{j+r}\) contains more than \(U/4\) prime
divisors of \(n\).

The covering argument gives a divisor of \(n\) in
\([\sqrt{n/J(n)},\sqrt{nJ(n)}]\). Its complementary divisor lies in the
same interval, and one of the two, say \(b\), contains more than \(U/8\)
primes from that same \(I_{j+r}\). It satisfies
\[
 \sqrt{x/(4U)}\le b\le\sqrt{2Ux}.
\]
For each \(b\), the congruences modulo \(p^2\) for \(p\mid b\) allow
at most \(1+x/b^2\) values of \(n\le x\).

For \(t\ge2\), the number of integers \(b\le z\) with at least \(t\)
prime factors in a single \(I_j\) is at most
\[
 \frac{z}{t!}\sum_{j\ge1}\Bigl(\sum_{p\in I_j}\frac1p\Bigr)^t
 \ll z\,\frac{c_1^t}{t!}
\]
for an absolute constant \(c_1\). Indeed, count the multiples of each
product of \(t\) distinct primes, and use Chebyshev's bound
\(\sum_{p\in I_j}1/p\ll1/j\). Taking \(t=\lfloor U/8\rfloor\) and
summing \(1+x/b^2\) by partial summation, the contribution of this
\(U\) is \(O(\sqrt{xU}\,c_1^t/t!)\) when \(U\ge16\). For the finitely
many smaller \(U\) it is \(O(\sqrt x)\). Summing over \(U\), and then
over dyadic intervals for \(n\), proves the assertion.
\end{proof}

For \(G_h(x)\), the local calculation in Section~\ref{sec:intro}
gives \(p-1\mid h(n-1)\) for every \(p\mid n\). For \(a\mid n\)
write
\[
 m(a)=m_h(a)=\frac{\lambda(a)}{\gcd(\lambda(a),h)},\qquad m_h(1)=1 .
\]
Then \(m(a)\mid n-1\), and \(m(a)\mid m(d)\) whenever \(a\mid d\mid n\).
In particular \(d\) and \(m(d)\) are coprime, and the Chinese remainder
theorem fixes a single class for \(n\) modulo \(d^2m(d)\). For
\(h=1\) this is the congruence used in~\cite{LPS}. The next lemma uses the divisor gaps to
choose \(d\) so that this modulus reaches \(x\).

\begin{lemma}\label{lem:code-divisor}
Suppose that \(\sqrt x<n\le x\) is counted by \(G_h(x)\).
Let \(a\) be the product of a final segment of its ordered prime
factors, with \(a^2m(a)\le x\). There is a divisor \(d\) of \(n\),
divisible by \(a\), such that
\[
 \sqrt{x/m(a)}\ \le d\le\ k\sqrt{x/m(a)}.
\]
For fixed \(x\) and \(h\), each such \(d\) determines at most one \(n\le x\).
\end{lemma}
\begin{proof}
The primes of \(n/a\) form an initial segment. Since
\(a^2m(a)\le x<n^2\), we have \(1\le \sqrt{x/m(a)}/a\le n/a\).
Lemma~\ref{lem:densediv} gives a divisor \(b\) of \(n/a\) with \(ab\) in
the required interval. For \(d=ab\) the modulus satisfies
\(d^2m(d)\ge d^2m(a)\ge x\), which gives the uniqueness.
\end{proof}

Put \(L=\log x\), \(\ell=\log L\), \(\eta=(\log\ell)/\ell\) and
\(\sigma=1-\eta\), so that \(\log\LL(x)=\eta L\).
For squarefree \(a\), \(m_h(a)=\lcm_{p\mid a}m_h(p)\).

\begin{lemma}\label{lem:exact-order}
Fix \(\beta>0\) and \(H=H(x)\ge1\) with \(\log H=o(L\log\ell)\).
Uniformly for \(h\le H\) and \(y\ge1\),
\[
 \sum_{\substack{a\ge y\ {\rm squarefree}\\m_h(a)\le\LL(x)^\beta}}
       \frac1a\ \le\ y^{-\eta}\LL(x)^{o(1)} .
\]
\end{lemma}
\begin{proof}
Write \(\LL=\LL(x)\). First, uniformly for \(u\le H\LL^\beta\),
\begin{equation}\label{eq:divisor-cost}
 V(u)=\sum_{e\mid u}e^{-\sigma}=L^{o(1)},\qquad
 E(u)=\prod_{p-1\mid u}(1+p^{-\sigma})\le\exp(L^{o(1)}) .
\end{equation}
Here and below \(p\) is prime. To verify the first estimate, the
geometric series for each prime dividing \(u\) gives
\(\log V(u)\le\sum_{r\mid u,\ r\ {\rm prime}}r^{-\sigma}+O(1)\).
For \(r\le\sqrt L\) the contribution is
\(O(\sqrt\ell\log\ell)\) by the reciprocal prime sum. For
\(\sqrt L<r\le L\), partial summation with Chebyshev's bound gives
\(O(1+1/\eta)\), using \(L^\eta=\ell\). The primes \(r>L\) contribute
at most \((\log u/\ell)(\ell/L)=o(\log\ell)\). Hence
\(\log V(u)=o(\ell)\). The second estimate follows from
\(\sum_{p-1\mid u}p^{-\sigma}\le V(u)\). Rankin estimates of this type
also occur in the study of pseudoprimes~\cite{Pom}.

For \(m\le\LL^\beta\), let
\[
 F(m)=\sum_{\substack{a\ {\rm squarefree}\\m_h(a)=m}}a^{-\sigma}.
\]
Every \(p\mid a\) in this sum satisfies \(p-1\mid hm\). Write
\(m=sR\), with \(s\) supported on primes at most \(L\) and \(R\) on
larger primes. Let \(Q_1,\ldots,Q_t\) be the full prime powers in \(R\),
one for each of its distinct prime factors. Since \(m_h(a)\) is a
least common multiple, for every \(Q_i\) there is a prime \(p\mid a\)
with \(Q_i\mid p-1\). Choose such a prime for each \(i\), and partition
the indices according to equality of the chosen primes. For a block
with product \(Q\), the sum of the possible prime weights is at most
\[
 \sum_{\substack{Q\mid p-1\\p-1\mid hm}}p^{-\sigma}
 \le Q^{-\sigma}\sum_{v\mid hm/Q}v^{-\sigma}.
\]
The remaining prime factors of \(a\) have total Euler product at most
\(E(hm)\). In the sum over distinct chosen primes we may drop the
distinctness requirement after extracting their weights. Put
\(V_*=\max_{u\le H\LL^\beta}V(u)\) and \(E_*=\max_{u\le H\LL^\beta}E(u)\).
The number of partitions is at most \(t!\), since disjoint cycles with each
block in increasing order give an injection into the permutations.
This proves
\[
 F(m)\le E_*\,t!\,V_*^t R^{-\sigma},
\]
also for \(R=1\).

Fix \(0<\theta<1/2\). When summing this bound with weight \(m^{-\theta}\),
each set of \(t\) distinct primes in \(R\) occurs in \(t!\) orders.
Enlarging both sums over \(s\) and \(R\) gives
\[
 \sum_{m\le\LL^\beta}m^{-\theta}F(m)
 \le E_*\prod_{r\le L\ {\rm prime}}(1-r^{-\theta})^{-1}
 \sum_{t\ge0}
 \Bigl(V_*\sum_{r>L\ {\rm prime}}\sum_{e\ge1}
                      r^{-e(\sigma+\theta)}\Bigr)^t .
\]
The product is at most \(\exp(O_\theta(L^{1-\theta}))\).
The inner sum over \(r\) and \(e\) is \(O_\theta(L^{-\theta/2})\), since
\(\sigma+\theta\ge1+\theta/2\) for large \(x\). Thus the geometric
series is bounded, and the right side is \(\LL^{o(1)}\).
Removing the weight costs at most \(\LL^{\beta\theta}\).
Taking the limit superior of the logarithm divided by
\(\log\LL\), and then letting \(\theta\) decrease to zero,
gives \(\sum_{m\le\LL^\beta}F(m)\le\LL^{o(1)}\).
Finally \(a^{-1}\le y^{-\eta}a^{-\sigma}\) for \(a\ge y\).
\end{proof}

\begin{proof}[Proof of the family bound in Theorem~\ref{thm:count} for \(\mu=-1\)]
Write \(\LL=\LL(x)\) and \(Z=\LL^c\). By the bound for \(W\), the
integers \(n\le\sqrt x\) contribute \(O(x^{1/4})\). For each larger
\(n\) counted by the union, choose \(j\le Z\) such that \(n\) satisfies
the congruence with multiplier \(g=hj\). In particular
\(m_g(d)\mid n-1\) for \(d\mid n\), and \(m_h(d)\le j\,m_g(d)\).

The divisor supplied by Lemma~\ref{lem:code-divisor} for the multiplier
\(g\) determines at most one \(n\) once \(m_g(d)\) is specified. As
\(j\) varies, \(m_g(d)\) is a divisor of \(\lambda(d)\). Thus each
\(d\) accounts for at most \(\tau(\lambda(d))=\LL^{o(1)}\) integers,
uniformly for \(d\le x\), where \(\tau\) counts divisors. We also use
\(\tau(u)=\LL^{o(1)}\) uniformly for \(u\le HZ\LL\). Indeed
\(\log\tau(u)\ll\log(3u)/\log\log(3u)\), by splitting the prime divisors
at \(\sqrt{\log(3u)}\), and the hypothesis on \(H\) gives the asserted
uniformity. Note also that \(k=\omega(n)\le\log_2x\) in
Lemma~\ref{lem:code-divisor}.

Call the product \(a\) of a final segment of the prime factors of \(n\)
\emph{eligible} if \(a^2m_g(a)\le x\). Let \(p\) be the largest prime factor
of \(n\). Then \(a=p\) is eligible, since \(p^2m_g(p)\mid n-p\). Whenever an
eligible \(a\) has \(m_g(a)>\LL\), Lemma~\ref{lem:code-divisor} gives
\(d\le(\log_2x)\sqrt{x/\LL}\), and these \(d\) account for
\(\sqrt x\,\LL^{-1/2+o(1)}\) integers \(n\). This handles the case
\(m_g(p)>\LL\).

If \(m_g(p)\le\LL\) and \(p>Z\LL^2\), write \(u=m_h(p)\le Z\LL\).
For fixed \(u\) there are at most \(\tau(hu)\) possibilities for \(p\),
since \(p-1\mid hu\). Taking \(a=p\) gives \(p\mid d\) and
\(d\le(\log_2x)\sqrt x\). Counting the multiples of \(p\), and then
allowing all possible values of \(m_g(d)\), gives at most
\[
 \sqrt x\,\LL^{o(1)}\,\frac{Z\LL}{Z\LL^2}
 =\sqrt x\,\LL^{-1+o(1)}
\]
integers in this case.

It remains to consider \(p\le Z\LL^2\). Put \(y=\sqrt{x/(Z^3\LL^7)}\),
and form \(a\) from the prime factors of \(n\) in decreasing order,
stopping as soon as \(a\ge y\) or \(m_g(a)>\LL\). This happens because
\(n>\sqrt x\). Before the last step the product was less than \(y\)
and its reduced exponent at most \(\LL\), so \(a\le yZ\LL^2\) and
\(m_g(a)\le Z\LL^3\). Consequently \(a^2m_g(a)\le x\).
The case \(m_g(a)>\LL\) was handled above. Otherwise
\(a\ge y\) and \(m_h(a)\le Z\LL\), and the divisor \(d\) is a multiple of
\(a\) with \(d\le(\log_2x)\sqrt x\). Lemma~\ref{lem:exact-order} with
\(\beta=c+1\) bounds the contribution of this case by
\[
 \sqrt x\,\LL^{o(1)}y^{-\eta}
 =\sqrt x\,\LL^{-1/2+o(1)} ,
\]
since \(\log y=(1/2+o(1))L\). All estimates are uniform in \(h\le H(x)\).
\end{proof}

\section{A certificate for the size bounds}\label{sec:digits}
Fix a trial value \(X\) and suppose that a counterexample \(n\le X\)
exists. Both congruences in \eqref{eq:local} force certain prime powers
to divide the values of suitable polynomials at \(n\). Comparing these
divisors with upper bounds for the same values, and combining the result
with \eqref{eq:value}, gives an inequality for \(\log n\). If it shows
\(n>X\), the trial value is excluded.

\subsection{Polynomial divisors and incompatible primes}\label{sec:edgeweights}
Write \(F^{[j]}(c)=[y^j]F(c+y)\) for the \(j\)th Taylor coefficient of
\(F\) at \(c\). A \emph{table} consists of integer polynomials \(F\) of
degree at most \(d\) and a list of \emph{rows} \((r,k,q,e,t)\). In each
row, \(r\) is a prime, the \emph{modulus prime} of the row, and \(k,t\)
are nonnegative integers; different rows have different modulus primes.
If \(t>0\), the row also names a prime \(q\) and an integer \(e\ge1\)
with \(r^e\mid q-1\).

\begin{lemma}\label{lem:polynomial}
Suppose that every polynomial \(F\) of a table satisfies, in every row,
\begin{align*}
 r^{2(k-j)}&\mid F^{[j]}(r) &&(0\le j<k),\\
 r^{e(t-j)}&\mid F^{[j]}(1) &&(0\le j<t).
\end{align*}
Let \(n\) satisfy \eqref{eq:local} for every prime \(p\mid n\). In each
row, \(r^{2k}\) divides \(F(n)\) if \(r\mid n\), and \(r^{et}\) divides
\(F(n)\) if \(t>0\) and \(q\mid n\). The product of the applicable factors
over all rows divides \(F(n)\).
\end{lemma}
\begin{proof}
If \(r\mid n\), expand \(F(r+(n-r))\) using \(r^2\mid n-r\). If
\(q\mid n\), expand at \(1\) using \(r^e\mid q-1\mid n-1\). In each
expansion every term has the asserted divisor. The two alternatives in
one row exclude each other, since \(r\mid n\) and \(q\mid n\) would give
\(r\mid q-1\mid n-1\). The rows have distinct modulus primes, so the
divisors multiply.
\end{proof}

Let \(D_i(n)\) be the product in Lemma~\ref{lem:polynomial} for table
\(i\); it is composed of modulus primes. The polynomials of a table have
no common root in a specified prime field, so at least one of them is
nonzero at \(n\), and \(D_i(n)\) is at most the largest of the values
\(|F(n)|\). An upper bound for
\(\max_{F}\log_2\sum_j|[x^j]F|X^j\) therefore bounds \(\log_2 D_i(n)\).
Write \(h_i\) for the verified upper bound used for table \(i\), its
\emph{height}.

Fix an integer scale \(s\) and integers \(0\le\ell_p\le s\log_2p\). The
\emph{credits} \(G_{i,p}\) of table \(i\) start at zero. For each factor
\(r^{2k}\) in Lemma~\ref{lem:polynomial} add \(2k\ell_r\) to \(G_{i,r}\),
and for each alternative \(r^{et}\) add \(et\ell_r\) to \(G_{i,q}\). Then
\(\sum_{p\mid n}G_{i,p}\le s\log_2D_i(n)\le sh_i\). For nonnegative
rationals \(\gamma_i\) this gives
\begin{equation}\label{eq:budget}
 E_p=\Bigl\lfloor\sum_i\gamma_iG_{i,p}\Bigr\rfloor,\qquad
 \sum_{p\mid n}E_p\le K=s\sum_i\gamma_i h_i .
\end{equation}

Let \(S\) be the set of prescribed prime factors of \(n\); it contains
every prime factor below \(17\). Let \(T\) be the set of the other prime
factors. Below a cutoff \(C\), let \(V\) be the set of \emph{eligible}
primes: the primes \(p\ge17\) outside \(S\) such that \(S\cup\{p\}\) is
normal. Join \(p<q\) in \(V\) when \(p\mid q-1\). By normality, \(T\cap V\)
is an independent set of this graph. Choose an integer
\(0<M\le C\lfloor s\log_2C\rfloor\), and put
\(w_p=\max(0,\lceil M/p\rceil-\ell_p-E_p)\) for \(p\in V\). Give the edges
nonnegative prices \(f_{pq}\) whose sum at each vertex \(p\) is at most
\(2w_p\). Every edge has an endpoint outside \(T\), and so
\(\sum_{p\in T\cap V}w_p\le B_{\mathrm{graph}}\), where
\(B_{\mathrm{graph}}=\sum_{p\in V}w_p-\tfrac12\sum_{\{p,q\}}f_{pq}\).
For \(p\ge C\) we have \(M/p\le s\log_2p\). Summing over \(T\) and
using \(\sum_{p\in T}1/p>1-\sum_{p\in S}1/p\), which follows from
\eqref{eq:value}, together with \eqref{eq:budget}, gives the
\emph{certificate inequality}
\begin{equation}\label{eq:dual}
 s\log_2 n>
 \sum_{p\in S}(\ell_p+E_p)+M\Bigl(1-\sum_{p\in S}\frac1p\Bigr)-K-B_{\mathrm{graph}} .
\end{equation}
An integral flow supplies the prices, as in~\cite{Hughes}.
The certificate does not depend on how the prices were found: checking
their signs, the edges and the sums at the vertices suffices for
\eqref{eq:dual}.

The idea behind \eqref{eq:dual} is linear-programming duality. A prime
factor \(p\) contributes \(1/p\) to the reciprocal sum, which exceeds one
by \eqref{eq:value}, and \(\log_2p\) to \(\log_2n\). The multiplier \(M\)
converts the first quantity into the second: a prime \(p\ge C\) satisfies
\(M/p\le s\log_2p\), so it pays in size for its share of the reciprocal
sum, while a prime \(p<C\) may fall short by \(w_p\). Normality forbids
both ends of an edge from dividing \(n\), and the prices turn this into
the bound \(B_{\mathrm{graph}}\) for the total shortfall. A table lowers the shortfall of
the primes it credits, at the cost \(K\), which grows with \(X\).

\subsection{A worked example}\label{sec:example}
The following instance of \eqref{eq:dual} can be checked by hand. Take
\(S=\{3\}\), so that \(3\) is the only prime factor of \(n\) below \(17\)
and every other prime factor is \(2\bmod 3\). Take the scale \(s=1\),
\(\ell_p=\lfloor\log_2p\rfloor\), the cutoff \(C=60\) and
\(M=C\lfloor\log_2C\rfloor=300\). Then
\[
 V=\{17,23,29,41,47,53,59\},
\]
with the two edges \(\{23,47\}\) and \(\{29,59\}\), since
\(23\mid 46\) and \(29\mid 58\). Every prime \(p\ge60\) satisfies
\(300/p\le5<\log_2p\).

Without tables we have \(K=0\) and \(E_p=0\), and the weights
\(w_p=\lceil300/p\rceil-\ell_p\) are
\[
 \begin{array}{l|ccccccc}
 p&17&23&29&41&47&53&59\\ \hline
 w_p&14&10&7&3&2&1&1
 \end{array}
\]
The prices \(f_{23,47}=4\) and \(f_{29,59}=2\) are admissible, since
\(4\le2w_{47}\) and \(2\le2w_{59}\). Hence \(B_{\mathrm{graph}}=38-3=35\), and
\eqref{eq:dual} reads
\[
 \log_2n>1+300\cdot\tfrac23-35=166 .
\]

Now add one table of linear forms at the trial value \(X=2^{16}\), with
the rows \((r,k,q,e,t)=(3,1,0,0,0)\), \((17,1,0,0,0)\), \((23,1,0,0,0)\)
and \((2,0,17,4,1)\), written as in the data files; the last row uses
\(2^4\mid17-1\). For a linear \(F\), the conditions of
Lemma~\ref{lem:polynomial} say that \(F(3)\), \(F(17)\), \(F(23)\) and
\(F(1)\) are divisible by \(3^2\), \(17^2\), \(23^2\) and \(2^4\),
respectively. The forms
\[
 F_1(x)=8x+947{,}784,\qquad F_2(x)=21x-263{,}925
\]
satisfy these conditions; for instance \(F_1(17)=17^2\cdot3{,}280\) and
\(F_2(23)=-23^2\cdot498\). Their coefficient matrix has determinant
\(-22{,}014{,}864=-3^2\cdot17^2\cdot23^2\cdot2^4\), so \(F_1(n)\) and
\(F_2(n)\) are not both zero. Both sums \(|u|X+|v|\) for \(ux+v\) lie
between \(2^{20}\) and \(2^{21}\), so the height is \(h=21\). With
\(\gamma=1\), the credits are \(E_3=2\ell_3=2\),
\(E_{17}=2\ell_{17}+4\ell_2=12\) and \(E_{23}=2\ell_{23}=8\). The weights
of \(17\) and \(23\) drop to \(2\) and \(2\), the same prices remain
admissible, and \(B_{\mathrm{graph}}=18-3=15\). Now \eqref{eq:dual} reads
\[
 \log_2n>(1+2)+200-21-15=167>16,
\]
which contradicts \(n\le X\). In this example the table contributes
\(22\) units, through \(E_3\) and the lower weights of \(17\) and \(23\),
and costs \(21\), so it gains a single unit. The tables
behind Theorems~\ref{thm:size}--\ref{thm:large} have between \(16{,}467\)
and \(52{,}095\) rows each.

\subsection{The prefixes and the five-prime case}\label{sec:projective}
Put \(Y=1.3\cdot10^{235698}\). The finite checks of
Section~\ref{sec:trials}, summarized in Table~\ref{tab:map}, reduce
Theorem~\ref{thm:below} as follows. There are fifteen normal prefixes.
For twelve of them, \eqref{eq:dual} with \(K=0\) gives
\(\log_{10}n>271{,}994\). For \(\{7,11,13\}\), and for \(\{5,7,13\}\)
with \(17\) or \(19\) absent, the linear tables give
\(\log_{10}n>236{,}401\) or more at the trial value \(10^{235000}\).
Raising the decimal trial exponent by \(u\) costs at most
\(u\sum_i\gamma_i\deg F_i<u\) in these cases, so they exclude \(n\le Y\).
For the remaining prefix outside \(A\mid n\), namely \(\{5,7\}\), the nine
linear tables give \(\log_{10}n>235{,}696.84\) for \(n\le10^{235696}\),
and short integer combinations of each pair of linear forms exclude the
rest of the interval up to \(Y\) (Section~\ref{sec:longer}). This proves
\(A\mid n\) for \(n\le Y\). Two more evaluations with \(K=0\) exclude
\(11\nmid\lambda(n)\) and \(23\nmid n\lambda(n)\) when \(A\mid n\) and
\(n\le Y\). Since \(p-1\mid\lambda(n)\) for \(p\mid A\) and
\(\lcm(4,6,12,16,18)=144\), the factor \(1584=11\cdot144\) of
\(\lambda(n)\) follows.

It remains to exclude \(A\mid n\) for \(n\le X=5\cdot10^{65319}\). Twenty-six
tables at the trial value \(10^{65285}\) give \(\log_{10}n>65{,}287.76\).
Each of the first two of them admits three degree-ten polynomials, whose
common divisor can be bounded more sharply than the height of any single
polynomial.

\begin{lemma}\label{lem:height-form}
Let \(f_0,f_1,f_2\in\mathbb Z[x]\) have degree at most \(d\), let
\(Q\in\mathbb Z[Z_0,Z_1,Z_2]\) be homogeneous of even degree \(\delta\)
and positive away from the origin over \(\mathbb R\), and let \(N\)
be a positive integer. Suppose that
\[
 N\mid Q(f_0(j),f_1(j),f_2(j))\qquad(0\le j\le d\delta).
\]
If an integer \(D\) divides all three \(f_i(n)\), these values are not all
zero, and \(\gcd(D,N)=1\), then
\[
 ND^\delta\le Q(f_0(n),f_1(n),f_2(n)).
\]
\end{lemma}
\begin{proof}
The composition has degree at most \(d\delta\). Its forward differences at
zero through order \(d\delta\) are divisible by \(N\), so Newton's formula
with the integer-valued binomial polynomials gives divisibility by \(N\)
at every integer. Homogeneity gives divisibility by \(D^\delta\).
Coprimality and strict positivity give the inequality.
\end{proof}

For each of the two triples, the supplied form \(Q=\sum_\alpha c_\alpha Z^\alpha\)
has degree ten, and its modulus \(N_0\) is the \(768\)th power of a product of
\(66\) distinct primes between \(10^7\) and \(1.0002\cdot10^7\). Every
modulus prime in the first two tables is at most \(1{,}528{,}537\), below
the cutoff \(C=2{,}550{,}000\), so \(N_0\) is coprime to \(D_i(n)\), as
Lemma~\ref{lem:height-form} requires. The checker tests the composition at
\(0,\ldots,100\) modulo each prime power. After the substitution
\(Z_2\mapsto2^{165}Z_2\), each pure tenth-power coefficient exceeds the sum
of the absolute values of the mixed coefficients; at the coordinate of
largest absolute value this proves strict positivity away from the origin.
Writing \(H_j=\sum_k|[x^k]f_j|X^k\), the lemma gives
\[
 \log_2 D_i(n)\le\frac1{10}
 \log_2\Bigl(N_0^{-1}\sum_\alpha |c_\alpha|
 H_0^{\alpha_0}H_1^{\alpha_1}H_2^{\alpha_2}\Bigr).
\]
The two bounds, rounded upward to bits, are \(2{,}310{,}934\) and
\(2{,}330{,}028\). Using the unrounded rational bounds in \eqref{eq:dual}
with the five fixed primes, the remaining \(24\) tables at the trial value
\(X\) and scale \(262{,}144\) gives \(\log_2n-\log_2X>0.020\). This
contradicts the trial and proves Theorem~\ref{thm:size}.

\begin{remark}[Why the forms help]\label{rem:forms}
The composition map \(Q\mapsto Q(f_0,f_1,f_2)\) sends the
\(66\)-dimensional space of ternary forms of degree ten to the
\(101\)-dimensional space of polynomials of degree at most \(100\). Its
kernel contains the implicit equation \(\Phi\) of the plane curve
parametrized by \((f_0:f_1:f_2)\). For both triples the map has rank \(65\)
modulo each prime factor of \(N_0\), so its kernel there is spanned by
\(\Phi\); the \(65\) conditions at \(x=0,\ldots,64\) alone also have rank
\(65\). Hence a form whose composition vanishes modulo \(N_0\) at
\(0,\ldots,64\) is congruent to a multiple of \(\Phi\) modulo \(N_0\), and
\(N_0\) then divides its composition identically. This is why the
construction in Section~\ref{sec:homdata} imposes only \(65\)
interpolation conditions, while Lemma~\ref{lem:height-form} is stated with
the \(101\) points \(0,\ldots,100\), all of which the checker tests.

The same observation explains the gain. The admissible forms make up the
lattice \(\mathbb Z\Phi+N_0\mathbb Z^{66}\) of determinant \(N_0^{65}\),
so a reduced vector has coefficients of size about \(N_0^{65/66}\), and
\(Q/N_0\) has coefficients of size about \(N_0^{-1/66}\). Since
\(D_i(n)^{10}\le Q(f_0(n),f_1(n),f_2(n))/N_0\), the bound for
\(\log_2D_i(n)\) lies roughly \((\log_2N_0)/660\approx1{,}786\) bits below
the common height of the three polynomials. The scaling of \(Z_2\) costs
a little of this: for the two tables the bounds lie \(1{,}727\) and
\(1{,}729\) bits below the height of the best single polynomial. The proof does not use these facts; the program
\fn{check_implicit_rank.py} verifies them.
\end{remark}

Finally, suppose that a vertex \(p\in V\) does not divide \(n\). Then the
bound \(B_{\mathrm{graph}}\) can be lowered by \(\rho_p=w_p-\tfrac12\sum_qf_{pq}\ge0\), the
part of the weight of \(p\) left after it pays its incident prices
(Section~\ref{sec:homdata}). If \(\rho_p\) exceeds the amount by which
the right side of \eqref{eq:dual} falls short of \(s\log_2X\) at a trial
value \(X\), then \(p\) divides every counterexample \(n\le X\). At \(10^{79900}\) this applies to \(p=59\), which
completes the proof of Theorem~\ref{thm:below}. At \(10^{65500}\) the same
test forces \(230\) primes besides the five in \(A\). Their cofactor
congruences and Korselt's criterion fix a single class modulo a
\(1{,}780\)-digit integer. Section~\ref{sec:homdata} gives the five trial
values and the residue calculation.

\section{Prime divisors and the Carmichael exponent}\label{sec:prime-main}
Let \(\omega_{>y}(n)\) be the number of prime factors of \(n\) greater
than \(y\). Take \(z=321{,}000\) and \(w(p)=\max(0,z/p-\ind_{p>y})\).
Then \eqref{eq:value} gives \(\omega_{>y}(n)>z-\sum_{p\mid n}w(p)\).
The graph bound of Section~\ref{sec:edgeweights}, over the fifteen
possible prefixes, gives the following lower bounds, rounded down.
\[
 \begin{array}{c|rrr}
 y&100{,}000&200{,}000&300{,}000\\ \hline
 \omega_{>y}(n)\text{ exceeds}&5226.70&2782.70&464.70
 \end{array}
\]
For the largest prime divisor, suppose that all prime factors are at most
\(721{,}282\). For fourteen prefixes, the graph bound with weights
\(\lceil10^{12}/p\rceil\) bounds the reciprocal sum by less than
\(0.98447\). The largest of the fourteen bounds occurs at \(S=\{5,7\}\),
where it is \(641{,}612{,}001{,}331/10^{12}+1/5+1/7\). For \(\{5,7,13\}\),
dividing each auxiliary polynomial by \(n^{\deg F}\) gives an upper bound
uniform in \(n\ge10^{65253}\). The resulting reciprocal sum is at most
\(999{,}994{,}927/10^9<1\), again contradicting \eqref{eq:value}.
Section~\ref{sec:primecap} gives the normalized inequality and its
coefficients. This proves Theorem~\ref{thm:large}.

\begin{theorem}\label{thm:structure}
For every counterexample, \(\omega(n-1)\ge\omega(\lambda(n))\ge151\).
If \(n\not\equiv1\pmod{12}\), more than \(10^{60}\) distinct primes
above \(10^{62}\) divide \(n\). If \(n\equiv3\pmod4\), then
\(\omega(\lambda(n))>10^6\), and more than \(10^{7400}\) distinct primes
greater than \(10^{7402}\) divide \(n\); in this case \(n\) has more than
\(7402\cdot10^{7400}\) decimal digits.
\end{theorem}

\begin{proof}
Every prime \(p\mid n\) lies outside \(\supp\lambda(n)\), the set of
primes dividing \(\lambda(n)\), and all prime divisors of \(p-1\) lie in
\(\supp\lambda(n)\). If \(\supp\lambda(n)\) contains at most \(150\)
primes, the reciprocal sum over all such \(p\) is at most one
(Lemma~\ref{lem:support}). That calculation bounds an Euler product over
the possible predecessors \(d=p-1\), subtracting terms for which \(d+1\)
is composite; its \(1{,}114\) terminal cases all give upper bounds below
one. This contradicts \eqref{eq:value}, and \(\lambda(n)\mid n-1\) gives
the bound for \(\omega(n-1)\).

If \(n\equiv3\pmod4\), all \(p\mid n\) are \(3\bmod4\), and \(\omega(n)\)
is odd. Multiplying the Legendre symbols \(\bigl(\frac{n/p}{p}\bigr)=1\)
and applying quadratic reciprocity gives
\((-1)^{\binom{\omega(n)}2}=1\), so \(\omega(n)\equiv1\pmod4\).
Reducing \eqref{eq:value} modulo four then gives \(4\mid v\), so the
reciprocal sum exceeds four. Section~\ref{sec:three} bounds the
contribution of the prime factors up to \(10^{7402}\) by \(3.99\), using
edge prices on incompatible primes up to \(10^7\) and explicit
estimates for primes in progressions~\cite{BMOR} above that point. More than \(10^{7400}\) larger
primes are therefore required. The same section shows that
\(\omega(\lambda(n))\le10^6\) would bound the full sum by less than four,
using the Euler product over the prime divisors of \(\lambda(n)\).

It remains to consider \(3\nmid n-1\). Every prime divisor other than
\(3\) is \(2\bmod3\). Their product modulo three, using
\(n/3\equiv1\pmod3\) when \(3\mid n\), shows that \(\omega(n)\) is odd.
Now \eqref{eq:value} gives an even \(v\), so the reciprocal sum exceeds
two. The corresponding upper bound through \(10^{62}\) is \(1.99\)
(Section~\ref{sec:twelve}). This forces more than \(10^{60}\) larger
primes, and covers the odd residue classes outside \(1\bmod12\) not
treated above.
\end{proof}

\clearpage
\section*{Verification in Lean}\label{sec:lean}
In the \texttt{Giuga} namespace, \fn{Counterexample} means that \(n>1\)
is composite and divides \(1+\sum_{a=0}^{n-1}a^{n-1}\). The function \fn{carmichael} is the
exponent of \((\mathbb Z/n\mathbb Z)^\times\). Lean proves that every
counterexample is squarefree. For squarefree \(n\), \fn{lambda_eq_carmichael}
identifies \fn{lambda}, defined by \(\lcm_{p\mid n}(p-1)\), with \fn{carmichael}.

\begin{center}
\small
\setlength{\tabcolsep}{3pt}
\renewcommand{\arraystretch}{1.13}
\begin{tabularx}{\linewidth}{@{}YL{.475\linewidth}@{}}
\toprule
Theorem and conclusion & Lean declaration or written proof\\
\midrule
\multicolumn{2}{@{}l}{\emph{Proved in Lean from the stated hypotheses}}\\[2pt]
\ref{thm:count}. \(W(x)\ll\sqrt x\) and \(W(m^2)\le140352m\) for \(m\in\mathbb N\).
  & \fn{Counting.weak_giuga_count}\newline \fn{Counting.square_cutoff}\\
\ref{thm:size}. \(n>5\cdot10^{65319}\).
  & \fn{theorem2}\\
\ref{thm:below}. All four divisibility conclusions.
  & \fn{theorem3_carmichael}\\
\ref{thm:large}. Largest prime divisor and all three counts.
  & \fn{theorem4}\\
\ref{thm:structure}. \(\omega(\lambda(n))>10^6\) for \(n\equiv3\pmod4\).
  & \fn{Support.million_prime_factors}\\
\ref{thm:structure} (proof). The reciprocal sum exceeds \(4\) for \(n\equiv3\pmod4\)
and \(2\) for \(3\nmid n-1\).
  & \fn{Theorem5Core.reciprocal_gt_four}\newline \fn{RevisedTail.reciprocal_gt_two}\\
\ref{thm:structure} (weaker bound). \(21\le\omega(\lambda(n))\le\omega(n-1)\) in all classes.
  & \fn{Support.support_at_least_twenty_one}\\
\midrule
\multicolumn{2}{@{}l}{\emph{Proved in Lean assuming additional numerical estimates}}\\[2pt]
\ref{thm:structure}. \(151\le\omega(\lambda(n))\), assuming the bounds at the
\(1{,}114\) leaves of the C++ calculation in Supplement~\ref{sec:support}.
  & \fn{SupportTrace.support_151_of_leaves}\newline
    Hypothesis \fn{SupportTrace.LeafEstimates}\\
\ref{thm:structure}. Large-prime counts, assuming the partial reciprocal sum
through \(10^{62}\) is at most \(1.99\) for \(3\nmid n-1\), and the sum through
\(10^{7402}\) is at most \(3.99\) for \(n\equiv3\pmod4\)
(Supplement~\ref{sec:three}).
  & \fn{RevisedTail.mod_three_count}\newline \fn{RevisedTail.mod_four_count}\newline
    \fn{RevisedTail.outside_one_count}\\
\midrule
\multicolumn{2}{@{}l}{\emph{Proved in the text only}}\\[2pt]
\ref{thm:count}. Uniform count over exponents and residues.
  & Supplement~\ref{sec:window}\\
\ref{thm:structure}. More than \(7402\cdot10^{7400}\) decimal digits for \(n\equiv3\pmod4\).
  & Multiply the prime divisors above \(10^{7402}\).\\
\bottomrule
\end{tabularx}
\end{center}

We used Lean~4.19.0 with Mathlib
\href{https://github.com/leanprover-community/mathlib4/commit/c44e0c8ee63ca166450922a373c7409c5d26b00b}{\small\texttt{c44e0c8ee63ca166450922a373c7409c5d26b00b}}.
The certificate checks for Theorems~\ref{thm:size}--\ref{thm:large}, the
\(21\)-prime bound and the million-prime bound use \fn{native_decide}. In this release,
\texttt{Lean.ofReduceBool} admits the results of native evaluation, so these
checks rely on Lean's compiler and runtime. For the million-prime bound,
\texttt{\#print axioms} reports
\begin{quote}\footnotesize\raggedright
\verb|'Giuga.Support.million_prime_factors' depends on axioms:|\newline
\verb|[propext, Classical.choice, Lean.ofReduceBool, Quot.sound]|
\end{quote}
The full theorem statements and axiom lists are in \fn{lean/verification.txt}
alongside the certificates and the Python and C++ checkers in~\cite{GSZenodo}.

\subsection*{Use of AI tools}
OpenAI’s ChatGPT and Codex helped with the explicit prime-factor bounds.
They also helped generate the certificates and write the verification programs and
the Lean proofs. Anthropic’s Claude helped revise an earlier draft and wrote the
optional interpolation-rank checker. The authors are responsible for the results and
exposition.

\clearpage
\setcounter{section}{0}
\renewcommand{\thesection}{S\arabic{section}}
\def\theHsection{supp.\arabic{section}}
\setcounter{equation}{0}
\renewcommand{\theequation}{S\arabic{equation}}
\def\theHequation{supp.\arabic{equation}}
\setcounter{table}{0}
\renewcommand{\thetable}{S\arabic{table}}
\def\theHtable{supp.\arabic{table}}
\setcounter{theorem}{0}
\renewcommand{\thetheorem}{S\arabic{theorem}}
\def\theHtheorem{supp.\arabic{theorem}}
\setcounter{lemma}{0}
\renewcommand{\thelemma}{S\arabic{lemma}}
\def\theHlemma{supp.\arabic{lemma}}
\setcounter{proposition}{0}
\renewcommand{\theproposition}{S\arabic{proposition}}
\def\theHproposition{supp.\arabic{proposition}}
\setcounter{corollary}{0}
\renewcommand{\thecorollary}{S\arabic{corollary}}
\def\theHcorollary{supp.\arabic{corollary}}
\section*{Supplementary material}\label{sec:supplement}
\markboth{Jos\'e Mar\'ia Grau and Ra\'ul S\'anchez Gal\'an}{Giuga's primality conjecture: supplement}

This supplement contains the finite case calculations for the size and
prime-divisor bounds, and the extensions to other power sums. Unprefixed
theorems, equations, lemmas, tables and sections refer to the paper, whose
notation we keep. In particular, a \emph{Giuga number} is a composite \(n\)
with \(n\equiv p\pmod{p^2}\) for every prime \(p\mid n\) (a weak Giuga
number in the terminology of~\cite{LPS}), a \emph{counterexample} is a
composite solution of Giuga's congruence, \(\lambda\) is the Carmichael
function, and \(A=5\cdot7\cdot13\cdot17\cdot19=146{,}965\).

\section{Reciprocal sums and varying residues}\label{sec:extensions}
For a Giuga number \(n\), the quantity
\(v=\sum_{p\mid n}1/p-1/n\) is a positive integer. The first result
uses the second condition in \textup{(\ref{eq:local})} as well.

\subsection{When the reciprocal sum has value one}
\begin{proposition}\label{prop:valueone}
Let \(n\) be a counterexample. If \(v\) in Equation~\textup{(\ref{eq:value})} is at least two,
then more than \(10^{11}\) distinct prime divisors of \(n\) exceed
\(10^{13}\). Consequently, every counterexample with at most
\(13\cdot10^{11}\) decimal digits satisfies \(v=1\) and
\(\omega(n)\equiv2\pmod8\).
\end{proposition}
\begin{proof}
Put \(Y=10^7\) and \(Z=10^{13}\). Let \(S\) be the set of prime divisors
of \(n\) up to \(53\). For every prime divisor \(p>53\) we have
\(\gcd(p-1,\prod_{r\in S}r)=1\). Hence
\[
 \sum_{\substack{p\mid n\\p\le Y}}\frac1p\le
 \sum_{r\in S}\frac1r+
 \sum_{\substack{53<p\le Y\\r\nmid p-1\ \text{for all }r\in S}}\frac1p.
\]
There are \(2{,}864\) normal subsets of the odd primes through \(53\).
After replacing each summand by \(\lceil10^{12}/p\rceil/10^{12}\)
(with \(p=r\) in the first sum), the largest bound is attained at the
empty set and equals \(1360935272324/10^{12}<1.361\).
The verifier sorts the primes \(53<p\le Y\) by the set of small primes
dividing \(p-1\), so each prime is sieved only once.

By~\cite[Corollary~1.7]{BMOR} with modulus one,
\(\lvert\pi(t)-\operatorname{Li}(t)\rvert<0.027t/\log^2t\), where
\(\operatorname{Li}\) denotes the logarithmic integral. This holds for
\(t\ge10^6\). On applying partial summation on \((Y,Z]\), the error
in replacing the sum of \(1/p\) by \(\log(\log Z/\log Y)\) is at most
\[
 0.027\left(\frac1{\log^2 Z}+\frac1{\log^2 Y}
            +\frac1{\log Y}-\frac1{\log Z}\right)<0.002,
\]
since \(\log Y>16\). Now \(\log(13/7)<0.62\). Thus all prime divisors
up to \(Z\) contribute less than \(1.361+0.62+0.002<1.99\).
If \(v\ge2\), the remaining divisors contribute more than \(1/100\).
Their number exceeds \(Z/100\), and their product exceeds
\(10^{13\cdot10^{11}}\).

The congruence \(v\equiv k-1\pmod8\), where \(k=\omega(n)\), also
appears in~\cite{Mavrotheris,Hughes,BG}; we include a proof so as not to
rely on these preprints. Write \(t\) for the
number of factors \(3\pmod4\). Multiplying the Legendre symbols
\(\bigl(\frac{n/p}{p}\bigr)=1\) and applying quadratic reciprocity gives
\((-1)^{\binom t2}=1\). Each odd residue modulo eight is its own
inverse. Expanding \(n=\prod_{p\mid n}(1+(p-1))\) modulo eight now gives
\(v\equiv\sum_{p\mid n} p-n\equiv k-1-4\binom t2\equiv k-1\pmod8\).
\end{proof}

\subsection{Counting a growing interval of residues}\label{sec:window}
The work on \(\mu\)-Sondow numbers in~\cite{GOS} considers the condition
\(\mu/n+\sum_{p\mid n}1/p\in\mathbb Z\).
For \(\mu=1\) this includes the primary pseudoperfect numbers, for which the sum is one.

\begin{corollary}\label{cor:residues}
For \(0\ne\mu\in\mathbb Z\) the number of composite \(n\le x\) satisfying
this integrality condition is
\[
 \ll \sqrt{x}\sum_{t\mid|\mu|}t^{-1/2}+\mu^2
\]
with an absolute constant. The number satisfying it for at least one
\(0<|\mu|\le B\) is \(O(B\sqrt{x}+B^3)\) for every \(B\ge1\).
\end{corollary}
\begin{proof}
We first prove a uniform estimate used in both counting problems. Fix
integers \(f\ge1\) and \(\nu\ne0\). The number of squarefree composite \(N\le z\)
coprime to \(f\) with \(v=f\sum_{p\mid N}1/p+\nu/N\in\mathbb Z\) is
\[
                    \ll \sqrt{fz}+\nu^2 .                         \tag{*}\label{eq:uniform-weak}
\]
For \(p\mid N\) one has \(p\mid fN/p+\nu\). Take the largest such \(p\)
and write \(N=ps\). If \(fs=-\nu\), then \(v=f\sum_{r\mid s,\ r\ {\rm prime}}1/r\)
is nonintegral, as multiplication by \(s\) and reduction modulo any prime
factor of \(s>1\) shows. Thus \(p\le fs+|\nu|\). If \(fs\le|\nu|\), then
\(N\le2\nu^2\). Discard \(N\le4\nu^2\) once.

Order the prime factors \(p_1<\cdots<p_k=p\) and put \(P_i=\prod_{j\le i}p_j\).
For \(i<k\), the difference \(v-f\sum_{j\le i}1/p_j\) is positive since
\(f/p+\nu/N>0\). Its denominator divides \(P_i\). Choose \(q=p_{i+1}\)
attaining \(J=\max_{i<k}p_{i+1}/P_i\). Since \(J\ge p_1\ge2\),
\(N/P_i\ge q>P_i\), hence \(N/P_i\ge\sqrt N>2|\nu|\). It follows that
\[
 \sum_{\substack{r\mid N,\ r\ {\rm prime}\\r\ge q}}q/r\ge J/(2f),
 \qquad J\le2fk .
\]
In each initial product the ratio of successive divisors is at most \(J\),
by the covering argument in Section~\ref{sec:counting}. In the range
\(z/2<N\le z,\ U\le J<2U\), with \(U\) dyadic, some prime interval
\([2^j,2^{j+1})\) contains at least \(U/(8f)\) factors of \(N\). One of two
complementary divisors \(b\) between \(\sqrt{z/(4U)}\) and \(\sqrt{2Uz}\)
contains at least \(U/(16f)\) of them. The congruences \(fN\equiv-\nu r\bmod r^2\)
for \(r\mid b\) prime determine a single class \(N\bmod b^2\).
Summing \(1+z/b^2\) over \(b\) gives \(O(\sqrt{zU})\). For \(U\ge32f\)
the block count in Section~\ref{sec:counting} multiplies this bound
by \(C^t/t!\), with \(t=\lfloor U/(16f)\rfloor\) and \(C\) absolute.
The dyadic sum is \(O(\sqrt{fz})\) in both ranges. Summing over dyadic
ranges for \(N\) proves \eqref{eq:uniform-weak}.

Now write \(n=tN\), where \(N\) is the product of its distinct prime
factors. Multiplication by \(n\) gives \(t\mid\mu\). For composite \(N\),
apply \eqref{eq:uniform-weak} with \(f=1,\ \nu=\mu/t,\ z=x/t\) and use
\(\sum_{t\mid|\mu|}(\mu/t)^2\le\zeta(2)\mu^2\). If \(N=p\) is prime,
compositeness gives \(p\mid t\) and \(n\le\mu^2\). For the second assertion
sum over \(\mu\), using \(\sum_{m\le B}\sum_{t\mid m}t^{-1/2}\le B\zeta(3/2)\).
\end{proof}

\begin{proof}[Proof of the family estimate in Theorem~\ref{thm:count}]
Write \(\LL=\LL(x)\), \(Z=\LL^c\) and \(g=hj\), with \(j\le Z\).
Fix a nonzero residue \(\mu\) with \(|\mu|\le B\).
If \(p^e\mid n\), the sum of the powers with a fixed positive exponent over a block of
\(p^e\) consecutive integers is divisible by \(p^{e-1}\).
Indeed, reduce modulo \(p^{e-1}\), group into \(p\) copies of the shorter
block, and induct on \(e\). Hence \(p^{e-1}\mid\mu\). Write \(n=fN\),
where \(f\) contains the full prime powers of \(n\) at primes dividing
\(\mu\). Then \(f\mid|\mu|\prod_{p\mid\mu}p\), \(f\le B^2\), and \(N\)
is squarefree and coprime to \(f\mu\). For every \(p\mid N\), the complete
power sum modulo \(p\) gives
\[
             fN/p\equiv-\mu\bmod p,\qquad p-1\mid g(n-1).
\]
The former congruences give the integrality in \eqref{eq:uniform-weak} with \(\nu=\mu\).
For fixed \(f,\mu\), \(N=1\) contributes at most one value. If \(N=p\)
is prime, \(p\mid f+\mu\). Unless \(f=-\mu\) this gives \(p\le f+B\).
In the other case \(f>1\), and \(p-1\mid hj(f-1)\) since \(n=fp\).
There are at most \(Z\max_{j\le Z}\tau(hj(f-1))=x^{o(1)}\) possibilities
by the divisor estimate in Section~\ref{sec:counting}.

For composite \(N\) put \(X=(4B+4)x\). We have \(X\le8Bx\) and \(B,f=\LL^{O(1)}\).
The range \(N\le\sqrt X\) contributes \(O(\sqrt f\,X^{1/4}+B^2)\) by \eqref{eq:uniform-weak}.
Otherwise take \(p\) largest in \(N\), \(s=N/p\). As above \(p\le fs+B\),
so \(p^2\le2x\) if \(p>2B\), and \(p^2\le4B^2\le x\) otherwise for large \(x\).
Put \(r_p=(1+\mu)p^2-\mu p\) and \(m_g(a)=\lambda(a)/\gcd(\lambda(a),g)\).
Then \(p^2m_g(p)\mid n-r_p\), since \(p\equiv1\bmod m_g(p)\).
Also \(|n-r_p|\le X\). First suppose \(n\ne r_p\). Call a final product
\(a\) of the ordered prime factors of \(N\) eligible if \(a^2m_g(a)\le X\).
Thus \(p\) is eligible. For each eligible \(a\), the divisor gaps of \(N/a\)
give a multiple \(d\mid N\) of \(a\) in
\[
       [\sqrt{X/m_g(a)},\,2f\omega(N)\sqrt{X/m_g(a)}] .
\]
Indeed \(1\le\sqrt{X/m_g(a)}/a\le N/a\). The residue \(\mu\) and \(d\)
fix \(n\bmod d^2\), and \(m_g(d)\mid n-1\). These moduli are coprime and
their product is at least \(X\). Allowing all \(j\) costs at most
\(\tau(\lambda(d))=\LL^{o(1)}\) choices per \(d\).

Write \(K=2f\log x/\log 2\), so the divisor selection costs at most \(K\).
An eligible \(a\) with \(m_g(a)>\LL\) gives \(d\le K\sqrt{X/\LL}\),
hence at most \(K\sqrt X\,\LL^{-1/2+o(1)}\) integers.
If \(m_g(p)\le\LL\) and \(p>Z\LL^2\), then \(u=m_h(p)\le Z\LL\)
and \(p-1\mid hu\). Each \(u\) allows at most \(\tau(hu)=\LL^{o(1)}\)
primes. Counting multiples of each \(p\) up to \(K\sqrt X\) gives
\(K\sqrt X\,\LL^{-1+o(1)}\) in total. For \(p\le Z\LL^2\) multiply
the primes downwards until \(a\ge y=\sqrt{X/(Z^3\LL^7)}\) or
\(m_g(a)>\LL\). At that step \(a\le yZ\LL^2\) and \(m_g(a)\le Z\LL^3\),
so \(a\) is eligible. In the remaining case \(a\ge y\) and \(m_h(a)\le Z\LL\).
Lemma~\ref{lem:exact-order} bounds the sum of \(1/a\) by
\(y^{-\eta}\LL^{o(1)}\), where \(\eta=\log\LL/\log x\). Counting multiples
of \(a\) up to \(K\sqrt X\) gives \(K\sqrt X\,\LL^{-1/2+o(1)}\),
since \(\log y=(\tfrac12+o(1))\log x\) uniformly for \(B\le\LL^\beta\).

It remains to consider \(n=r_p\). For \(\mu\le-1\) one has \(r_p\le p<n\).
For \(\mu>0\), \(fs=(1+\mu)p-\mu\ge p\), hence \(p\le\sqrt x\) and
\(s\le(1+B)\sqrt{x}/f\). If \(q\mid s\) is prime, both \(\mu\) and
\(1+\mu\) are units modulo \(q\), and \(p\equiv\mu/(1+\mu)\bmod q\).
Substitution in \(fp(s/q)\equiv-\mu\bmod q\) gives
\(f(s/q)\equiv-(1+\mu)\bmod q\). Thus \eqref{eq:uniform-weak} counts the composite \(s\)
by \(O(\sqrt{1+B}\,x^{1/4}+(1+B)^2)\). A prime \(s\) divides \(f+1+\mu\),
and each \(s\) determines \(p\).

The small and exceptional ranges together contribute \(x^{1/4+o(1)}\),
even after summing over the \(O(B^3)=x^{o(1)}\) possible pairs \((\mu,f)\).
In the other ranges each pair contributes at most
\(f\sqrt{Bx}\,\LL^{-1/2+o(1)}\), uniformly. For \(M=|\mu|\prod_{p\mid\mu}p\)
we have \(\sum_{f\mid M}f=M\sum_{d\mid M}1/d\ll B^2\log(2B)\).
Summing over \(0<|\mu|\le B\), and absorbing the factor
\(\log(2B)=\LL^{o(1)}\), gives the asserted \(B^{7/2}\).
\end{proof}

\section{The numerical size certificates}\label{sec:trials}
Use \(S,s,h_i\) as in Section~\ref{sec:edgeweights}.
The base tables round each binary height up to the bit length
of \(\max_F\sum_j|[x^j]F|X^j\).
Write \(g_{i,p}\) for the unscaled credits \(2k\log_2r\) at \(p=r\)
and \(et\log_2r\) at \(p=q\), summed over the rows.

\subsection{Prime factors below seventeen}\label{sec:prefixes}
Initially \(S\) consists of all prime factors below \(17\).
Table~\ref{tab:prefix} uses \(s=65{,}536\) in \textup{(\ref{eq:dual})}, and
the cutoffs and integer multipliers for each row are in the data files.
For each degree-one table let \(m\) be the product of its assigned
prime powers. The Chinese remainder theorem gives \(a\bmod m\) equal
to \(r\bmod r^2\) or \(1\bmod r^e\), as prescribed. Two independent
pairs with \(v\equiv ua\bmod m\) give the admissible forms \(ux-v\).
A prime outside their determinant certifies the absence of a common
root. Related interpolation occurs in Chinese remainder codes~\cite{GSS}.
All conversions use \(332192/10^5<\log_2 10<332193/10^5\).

\begin{table}[htbp]
\caption{Lower exponents \(\log_{10}n>b\). A star assumes \(n\le10^{235000}\)
and a dagger assumes \(n\le10^{65281}\). The other rows have no size assumption.}
\label{tab:prefix}
\centering\small
\begin{tabular}{@{}lr@{\qquad}lr@{}}
\toprule
\(S\)&\(b\)&\(S\)&\(b\)\\
\midrule
\(\varnothing\)&442108&\(\{3,11\}\)&346426\\
\(\{3\}\)&473906&\(\{5,7\}\)&\(236028^{*}\)\\
\(\{5\}\)&301922&\(\{5,13\}\)&523865\\
\(\{7\}\)&319412&\(\{7,11\}\)&607756\\
\(\{11\}\)&356719&\(\{7,13\}\)&630013\\
\(\{13\}\)&359762&\(\{11,13\}\)&271994\\
\(\{3,5\}\)&304387&\(\{7,11,13\}\)&\(242696^{*}\)\\
\midrule
\(\{5,7,13\}\)&\(65287^{\dagger}\)&\multicolumn{2}{l}{}\\
\bottomrule
\end{tabular}

\end{table}

Only \(S=\{5,7,13\}\), equivalently \(455\mid n\), survives up to
\(10^{235000}\). Those factors alone give \(n\equiv2{,}107{,}105\bmod
2{,}484{,}300\) by \textup{(\ref{eq:local})}. The following four exclusions
use \textup{(\ref{eq:dual})} after deleting absent or incompatible vertices.
When \(d\nmid\lambda(n)\) we may also delete primes \(1\bmod d\).
Starred rows assume \(n\le10^{235000}\).
\[
\begin{array}{lll}
 \text{Fixed factors}&\text{Exclusion}&\log_{10}n>\\ \hline
 5,7,13&17\nmid n&236401^*\\
 5,7,13,17&19\nmid n&243543^*\\
 p\mid A&11\nmid\lambda(n)&419565\\
 p\mid A&23\nmid n\lambda(n)&286837
\end{array}
\]
The two unstarred rows have zero polynomial credits. When \(A\mid n\)
and \(11\mid\lambda(n)\), the five residues modulo \(p^2\) and
\(n\equiv1\bmod1584\) give
\begin{equation}\label{eq:exceptionalclass}
 n\equiv21{,}480{,}074{,}757{,}505\pmod{34{,}212{,}358{,}580{,}400}.
\end{equation}
The two branches at \(23\) require \(n\equiv23\bmod529\) or \(n\equiv1\bmod23\).

\subsection{Extending the trial values}\label{sec:longer}
Raising the decimal trial exponent by \(u\ge0\) multiplies the absolute
height of a degree-\(d\) table by at most \(10^{du}\).
Thus an estimate \(\log_{10}n>b\) at \(10^t\) becomes
\(\log_{10}n>b-u\Gamma\) at \(10^{t+u}\), with \(\Gamma=\sum_i\gamma_i d_i\).
For \(S=\{7,11,13\}\) and the two starred exclusions above,
\(\Gamma<1\) and \(b\ge236401\), enough through \(1.3\cdot10^{235698}\).
For the five primes in \(A\), the \(26\) tables at \(10^{65285}\) give
\(\log_{10}n>65287.76\) and \(\Gamma\le141/20\). These values are
used below to force individual prime divisors.

For \(S=\{5,7\}\), unimodular basis changes limit the increase in the nine
heights from trial \(10^{235000}\) to \(X_0=10^{235696}\) to between
\(1155\) and \(1157\) bits per table. Subtracting the exact weighted cost
from \(236028\) gives
\(\log_{10}n>235696.84\) under \(n\le X_0\).
For \(X_1=10^{235698}\) write \(H_i=\max_{t=X_0,X_1}\max(|F(t)|,|G(t)|)\)
for the transformed pair in table \(i\). For all primitive \((u,v)\)
with \(\max(|u|,|v|)\le128\), the checker excludes integer roots of
\(uF+vG\) in \([X_0,1.3X_1]\) satisfying \(n\equiv5\bmod25\) and
\(n\equiv7\bmod49\). This only requires a division for each nonconstant
linear form.

Interchange \(F,G\) so \(|F(n)|\le|G(n)|\). Among the \(129\)
fractional parts of \(jF(n)/G(n)\), \(0\le j\le128\), two lie in the
same subinterval of length \(1/128\). Their difference gives a nonzero
combination with \(|u|,|v|\le128\). The root check applies after
dividing out \(\gcd(u,v)\). Thus \(0<|uF(n)+vG(n)|\le H_i/128\)
for \(n\in[X_0,X_1]\). Each assigned divisor divides the combination.
Using these heights in \textup{(\ref{eq:dual})} at scale \(262{,}144\) gives
\(\log_{10}n>235698.32\). Up to \(1.3X_1\) linear extrapolation from
the two endpoints increases each \(H_i\) by a factor at most \(1+60/99\).
Since \(\log_{10}(1.3)+0.951275005\log_{10}(1+60/99)<0.32\),
this excludes the remainder of the trial as well.

\subsection{Homogeneous forms and forced prime divisors}\label{sec:homdata}
Let \(v(j)\in\mathbb Z^{66}\) list the degree-ten monomials in the three
polynomial values \(f_0(j),f_1(j),f_2(j)\) of a table in
Section~\ref{sec:projective}. For each external prime \(p\) we find
\(u_p\) with last coordinate one and \(u_p\cdot v(j)\equiv0\pmod{p^{768}}\)
for \(0\le j<65\). Put \(N_0=\prod_p p^{768}\) and
\(\Lambda=\{z\in\mathbb Z^{66}:u_p\cdot z\equiv0\pmod{p^{768}}
\text{ for all }p\}\). Then \(N_0\Lambda^*\subseteq\mathbb Z^{66}\), since
\(N_0\mathbb Z^{66}\subseteq\Lambda\). In \(N_0\Lambda^*\) we select, after
the scaling \(Z_2\mapsto2^{165}Z_2\), coefficients close to a positive
multiple of \(Z_0^{10}+Z_1^{10}+Z_2^{10}\). The final positivity and the
\(101\) divisibilities of Lemma~\ref{lem:height-form} are checked
directly.

Only \(65\) conditions are imposed because, for both tables, the
composition map \(Q\mapsto Q(f_0,f_1,f_2)\) from ternary forms of degree
ten to polynomials of degree at most \(100\) has rank \(65\) modulo each
external prime, and so does its restriction to the points
\(0,\ldots,64\). Its kernel is spanned by the implicit equation \(\Phi\)
of the plane curve \((f_0:f_1:f_2)\), which has degree ten; we take
\(\Phi\) primitive. Modulo \(p^{768}\) the solutions of the \(65\)
conditions are therefore the multiples of \(\Phi\), so
\(u_p\equiv c_p\Phi\pmod{p^{768}}\) for a unit \(c_p\), and
\(u_p\cdot v(j)\equiv0\pmod{p^{768}}\) for every integer \(j\). It follows
that \(\Lambda=\{z:\Phi\cdot z\equiv0\pmod{N_0}\}\) and
\(N_0\Lambda^*=\mathbb Z\Phi+N_0\mathbb Z^{66}\), a lattice of determinant
\(N_0^{65}\). Its reduced vectors have coefficients of size about
\(N_0^{65/66}\), up to the scaling of \(Z_2\): the largest coefficient of
each form has \(1{,}161{,}384\) bits, while
\(\tfrac{65}{66}\log_2N_0\approx1{,}160{,}819\). This is the source of the
gain described in Remark~\ref{rem:forms}. At \(5\cdot10^{65319}\) the
best single polynomials of the two tables have heights of
\(2{,}312{,}661\) and \(2{,}331{,}757\) bits, against the bounds
\(2{,}310{,}934\) and \(2{,}330{,}028\) from
Lemma~\ref{lem:height-form}. The program
\texttt{check\_implicit\_rank.py} verifies the rank statements and these
heights; the proof does not use them.

Write \(\rho_p=w_p-\tfrac12\sum_qf_{pq}\). For every independent set \(T\),
\[
 B_{\mathrm{graph}}-\sum_{p\in T\cap V}w_p
  =\sum_{p\in V\setminus T}\rho_p+
   \tfrac12\sum_{\substack{\{p,q\}\ \mathrm{edge}\\p,q\notin T}}f_{pq}.
\]
Excluding \(p\) increases the lower bound for \(s\log_2n\) by at
least \(\rho_p\). At \(10^t\) the five-prime trial above costs at most
\((141/20)(t-65285)\) decimal units. Comparing this loss and the trial
exponent with each individual gain yields the following results.
\[
\begin{array}{r|r|r}
 t&\text{Further forced primes}&\text{Digits in the modulus}\\ \hline
 65{,}500&230&1780\\66{,}000&75&516\\70{,}000&7&47\\
 75{,}000&3&27\\79{,}900&1&19
\end{array}
\]
The last three sets are \(\{37,59,67,97,107,109,227\}\),
\(\{59,67,109\}\) and \(\{59\}\). Let \(P\) be the product of all forced
primes, including those of \(A\), and put \(m_P=\lcm(1584,\lambda(P))\).
Since \(\gcd(P,m_P)=1\), the congruences \(n\equiv p\pmod{p^2}\) for
\(p\mid P\) and \(n\equiv1\pmod{m_P}\) give one class modulo \(m_PP^2\).
All five moduli and representatives are in \texttt{forced\_progressions.json}.

\section{The remaining progression and the exponent defect}\label{sec:variations}
\subsection{A periodic sieve in the remaining progression}\label{sec:periodic}
Put \(X=10^{235698}\). For each prime factor \(q\) of a counterexample,
the divisors of \(q-1\) divide \(\lambda(n)\), and hence divide \(n-1\).
Testing several such divisors at once gives a restriction on
Equation~\eqref{eq:exceptionalclass}. The asymptotic bound in~\cite{LPS}
uses residue classes associated with divisors of a counterexample. Here
we count residue classes explicitly for the finite range \(n\le X\).

\begin{proposition}\label{prop:periodic}
For every counterexample \(n\le X\), at least two of \(27,32,29\)
divide \(\lambda(n)\). In each of the two classes at \(23\), the sieve
below retains less than one in \(3\cdot10^{24}\) lifts of
Equation~\eqref{eq:exceptionalclass} over a full period.
\end{proposition}
\begin{proof}
Use the lists
\begin{align*}
 \mathcal D&=(32,27,29,31,41,43,47,53,61,71,79,89,101,109,113,131),\\
 \mathcal F&=(37,59,67,73,83,97,107,163,173,179,193,199,223,227,233,257).
\end{align*}
For \(O\subseteq\mathcal D\), suppose that \(d\nmid n-1\) for each \(d\in O\).
For \(J\subseteq\mathcal F\), take precisely the primes in
\(\mathcal F\setminus J\) to divide \(n\). Discard a pair \((O,J)\) if two required primes
are incompatible, or if \(d\mid p-1\) for some \(d\in O\) and
\(p\in\mathcal F\setminus J\).

Take \(s=1024,\ C=1{,}650{,}000,\ M=C\ell_C\), with
\(\ell_q\le s\log_2 q\) computed by ten squarings with downward rounding as in the verification programs. Start with the primes \(23\le q<C\)
compatible with \(A\) and satisfying \(d\nmid q-1\) for all \(d\in O\).
Give \(q\) weight \(w_q=\max(0,\lceil M/q\rceil-\ell_q)\). For each
incompatible pair \(q<r\), in lexicographic order, assign the edge a
price equal to the smaller of the two unused endpoint weights. Next
delete the vertices in \(J\) and those incompatible with a prime of
\(\mathcal F\setminus J\). Write \(V\) for the remaining vertices. Then
\[
 B_{\mathrm{graph}}(V)=\sum_{q\in V}w_q-\sum_{\{q,r\}\subseteq V}f_{qr}
\]
bounds the weight of every compatible subset of \(V\). Indeed, its
complement meets every priced edge, and each vertex can pay its incident
prices. Equation~\textup{(\ref{eq:dual})}, with zero polynomial credits, gives
\[
 s\log_2 n>\sum_{p\mid A}\ell_p+M\frac{68{,}892}{146{,}965}-B_{\mathrm{graph}}(V).
\]
Discard the pair if this lower bound reaches \(235698s(332193/100000)\).
With just the three pairs of exclusions \(\{32,27\},\{32,29\},\{27,29\}\)
and no prescribed factor in \(\mathcal F\), this calculation gives respectively
\(\log_{10}n>384559,\ 372731,\ 340745\). The same deletions are valid
when \(d\nmid\lambda(n)\), proving the first assertion.

To count lifts, put \(e_d=d/\gcd(d,1584)\). Writing \(n=1+1584t\)
shows that \(d\mid n-1\) is equivalent to \(e_d\mid t\). The \(e_d\)
and the \(p^2\) for \(p\in\mathcal F\) are pairwise coprime and coprime to
\(23A\). Inside the old progression their joint period has multiplier
\[
 H_0=\prod_{d\in\mathcal D}e_d\,\prod_{p\in\mathcal F}p^2 .
\]
At a required \(p\in\mathcal F\), only \(n\equiv p\pmod{p^2}\) is possible.
At an absent \(p\), any of the \(p(p-1)\) unit classes can occur in
the sieve. Thus, a surviving pair with \(O\) the exact set of failed
divisibilities represents
\[
 \prod_{d\in O}(e_d-1)\prod_{p\in J}p(p-1)
\]
lifts. The sum over \(7{,}849{,}205\) surviving pairs, for \(5{,}859\)
distinct \(O\), divided by \(H_0\), lies strictly between
\(3.2553\cdot10^{-25}\) and \(3.2554\cdot10^{-25}\).
At the smaller cutoff \(10^{235000}\) the corresponding proportion is
between \(3.1947\cdot10^{-25}\) and \(3.1948\cdot10^{-25}\).
The program \texttt{verify\_residue\_sieve.cpp} computes the integer numerator and denominator.
The conditions used to reject \(O\) require only the failures in \(O\),
so an excluded \(O\) also excludes its supersets. The counts hold with
either of the earlier restrictions at \(23\) by coprimality.
\end{proof}

\subsection{The exponent defect}\label{sec:defect}
For a Giuga number \(n\), the \emph{exponent defect} is
\(\kappa(n)=\lambda(n)/\gcd(\lambda(n),n-1)\); we write \(\kappa=\kappa(n)\).
By~\cite{GOM}, the composite solutions of
\begin{equation}\label{eq:strong}
 \sum_{a=1}^{n-1}a^{k(n-1)}\equiv-1\pmod n
\end{equation}
are precisely the Giuga numbers with \(\kappa(n)\mid k\). Thus the subfamily with right-hand side \(-1\)
in Theorem~\ref{thm:count} consists of the Giuga numbers with
\(\kappa/\gcd(\kappa,h)\le\LL(x)^c\), and \(h=1\) gives the same count for
\(\kappa\le\LL(x)^c\). For squarefree \(n\), normality is equivalent to
\(\gcd(n,\lambda(n))=1\), or equivalently to \(\gcd(n,\kappa)=1\).

\begin{proposition}\label{prop:defect}
Let \(n\) be an odd Giuga number with normal prime factors.
Then \(n\kappa^{141/20}>5\cdot10^{65319}\). If \(146{,}965\nmid n\), then
\(n\kappa>10^{235696}\), and \(n>10^{235696}\) whenever \(\kappa\le7\).
If \(\kappa\le7\), then \(n>10^{65313}\). If \(146{,}965\nmid n\), then
\(n>10^{235000}\) whenever \(\kappa\le10^{1028}\) or \(\omega(\kappa)\le190\).
If \(\omega(\kappa)\le1\), then \(n\) has at least \(65{,}254\) digits.
\end{proposition}
\begin{proof}
If \(q\mid n\) triggers \(r^e\mid q-1\), put \(b=\min(e,\operatorname{ord}_r\kappa)\).
Then \(r^{e-b}\mid n-1\). Taylor expansion at one loses at most \(bt\)
powers of \(r\). The expansion at \(r\) still gives the full divisor. By normality the
two assignments in a row are disjoint. The assigned divisor in table
\(i\) therefore divides \(\kappa^{d_i}F(n)\), where \(d_i=\deg F\).
The lower bound in \textup{(\ref{eq:dual})} now applies in base ten to
\(\log_{10}n+\Gamma\log_{10}\kappa\), with \(\Gamma=\sum_i\gamma_i d_i\).
For one prime \(r\mid\kappa\) the loss is at most
\(\sum_i\gamma_i e_{ir}t_{ir}\log_{10}r\), with zero for absent rows.
The checked margins and losses at the base trials are
\[
\begin{array}{lrrr}
 S\text{ or exclusion} & \Gamma & \text{margin at least}&
 \text{loss per }r\text{ below}\\ \hline
 \{5,7,13\}  &7.044530412&6&34\\
 \{5,7\}     &0.951275005&1028&27/5\\
 \{7,11,13\} &0.413282888&7696&27/5\\
 455\mid n,\ 17\nmid n&0.783537681&1400&7\\
 455\cdot17\mid n,\ 19\nmid n&0.614055174&1400&7
\end{array}
\]
The last two loss bounds use \(r^e<10^7\). The other twelve prefixes
need no polynomial credits. Outside \(A\mid n\), the displayed margins
exceed the loss from \(\kappa\le10^{1028}\) or from at most \(190\) primes
of \(\kappa\), since \(190(27/5)=1026\) and \(190\cdot7=1330\).
For \(\omega(\kappa)\le1\), the first row gives \(65287-34=65253\)
through its trial range, and all other cases give more.

At \(10^{235696}\), the \(\{5,7\}\) row gives
\(\log_{10}n+0.951275005\log_{10}\kappa>235696.84\).
The remaining rows for \(A\nmid n\) have lower bound at least
\(236401-696\) with \(\Gamma<1\), or use zero credits.
Hence \(n\kappa>10^{235696}\), and \(0.951275005\log_{10}7<0.84\)
gives the assertion for \(\kappa\le7\).

Finally let \(X=5\cdot10^{65319}\), and suppose \(A\mid n\) and \(n\le X\).
For either triple in Section~\ref{sec:projective}, its assigned divisor
\(D_i(n)\) divides each \(\kappa^{10}f_j(n)\). Therefore
\(D_i(n)^{10}\mid\kappa^{100}Q(f_0(n),f_1(n),f_2(n))/N_0\), by homogeneity
and \(\gcd(D_i(n),N_0)=1\). Its binary height costs at most an extra
\(10\log_2\kappa\). The weighted loss over all tables is at most
\((141/20)\log_2\kappa\), and the certified trial gives
\(n\kappa^{141/20}>X\). If \(A\nmid n\) the preceding product estimate
suffices. For \(\kappa\le7\) use \(7^{141}<10^{120}\).
\end{proof}

\begin{corollary}\label{cor:doubled}
Every composite solution of Equation~\eqref{eq:strong} with \(k=2\)
has at least \(65{,}320\) decimal digits, and at least \(235{,}699\)
when \(146{,}965\nmid n\). If such a solution is even, more than \(600{,}000\)
of its prime divisors exceed \(10^7\).
\end{corollary}
\begin{proof}
For odd \(n\), \(\kappa\mid2\) gives normality. Proposition~\ref{prop:defect}
and the interval calculation in Section~\ref{sec:longer} apply. At
\(10^{235698}\) the \(\{5,7\}\) row loses at most
\(0.951275005\log_{10}2<0.32\). The other rows outside \(A\mid n\)
retain more than four decimal units of margin. For \(A\mid n\) the
five-prime trial at \(10^{65319}\) still gives a contradiction after
subtracting \(\sum_i\gamma_i d_i\) binary digits.

For even \(n=2m\), all the \(j=\omega(m)\) odd prime divisors are
\(3\bmod4\) because \(p-1\mid2(n-1)\). From \textup{(\ref{eq:value})} one gets
\(nv\equiv(-1)^j+2j-1\equiv0\bmod4\), so \(v\) is positive and even.
The odd primes must contribute more than \(3/2\) to the reciprocal sum.
For primes \(3\bmod4\) through \(10^7\) the sum, rounded upward at
scale \(10^{12}\), is at most \(1438206618631/10^{12}<1.44\).
Thus more than \(600{,}000\) larger primes are needed. Their product
exceeds \(10^{4200000}\).
\end{proof}
At \(k=4\), the integer \(30\) already satisfies \eqref{eq:strong}
since \(\lambda(30)=\kappa(30)=4\)~\cite{GOM}.

\subsection{A lower bound on the largest prime divisor}\label{sec:primecap}
We prove that an odd Giuga number with normal prime factors and
\(\omega(\kappa)\le1\) has a prime factor greater than \(721{,}282\).
This includes every counterexample. It also gives the same conclusion for
odd solutions with doubled exponent. For even solutions this follows
from Corollary~\ref{cor:doubled}.

Suppose that all prime factors are at most \(721{,}282\). For a
fixed prefix \(S\), the graph in Section~\ref{sec:edgeweights} bounds
the reciprocal sum through \(721{,}282\). Use weights
\(\lceil10^{12}/p\rceil\) on the eligible primes \(17\le p\le721{,}282\),
divide the graph bound by \(10^{12}\), and add \(\sum_{p\in S}1/p\).
Across the fourteen prefixes other than \(\{5,7,13\}\) the maximum
upper bound occurs at \(S=\{5,7\}\), where the graph bound is
\(641{,}612{,}001{,}331/10^{12}\). Adding \(1/5+1/7=12/35\) gives
\(6{,}891{,}284{,}009{,}317/(7\cdot10^{12})<0.98447\), the form in which
\texttt{verify\_cap.py} prints it; the factor \(5\) of the denominator
cancels. Hence only the prefix \(S=\{5,7,13\}\) remains.

Write \(X_0=10^{65253}\). Proposition~\ref{prop:defect} and its
single-prime estimate give \(n>X_0\). For any degree-\(d\) polynomial
\(F(x)=\sum_{j=0}^d a_jx^j\), the sum \(\sum_j|a_j|x^{j-d}\) decreases
weakly on the positive real axis. Thus the height \(h_i=h_i(X_0)\) of
table \(i\) gives, for every \(n\ge X_0\) and every form in that table,
\[
 |F(n)| < 2^{h_i}(n/X_0)^{d_i}.
\]
For each table choose a form that is nonzero at \(n\). All cofactor
moduli \(r^e\) in these tables are smaller than \(2^{22}\). Since at
most one modulus prime divides \(\kappa\), the proof of
Proposition~\ref{prop:defect} loses at most \(22d_i\) binary digits.
Let \(g_{i,p}\) be the table's credit in binary logarithms. Using
squarefreeness to write \(\log_2 n=\sum_{p\mid n}\log_2p\) gives
\begin{equation}\label{eq:normalized}
 \sum_{p\mid n}\bigl(g_{i,p}-d_i\log_2p\bigr)
    < h_i-d_i\log_2 X_0+22d_i.
\end{equation}
The right side is independent of the size of \(n\).

The certificate uses the first degree-ten table and nine new pairs of
linear forms. For each table it supplies a positive rational \(\mu_i\).
To bound \(10^6\sum_{p\mid n}1/p\), apply the graph estimate to the
weights
\[
 w_p=10^6/p+\sum_i\mu_i(d_i\log_2p-g_{i,p}).
\]
Keep the signed weights on the forced prefix and replace negative
weights on optional primes by zero. Add
\(\sum_i\mu_i(h_i-d_i\log_2 X_0+22d_i)\) to the resulting bound, by
Equation~\eqref{eq:normalized}. In the weights the checker rounds
\(1/p\) upward, bounds \(1024\log_2p\) above by the bit length of
\(p^{1024}\), and rounds each credit downward. In the constant it uses
\(2^{332192}<10^{100000}\). Dividing by \(10^6\) gives the upper bound
\(999994927/10^9<1\). This contradicts Equation~\textup{(\ref{eq:value})}.

The proof for \(N_y\) in Section~\ref{sec:prime-main} uses only
normality and \textup{(\ref{eq:value})}, so the three counts of large prime
factors apply to every odd Giuga number with normal prime factors.
The certificate rounds the weights upward at scale \(10^9\) before
taking the minimum over the fifteen prefixes.
\section{Restrictions from residues modulo three and four}\label{sec:three}
Suppose \(n\equiv3\pmod4\), and put \(k=\omega(n)\). Since
\(p-1\mid n-1\), every \(p\mid n\) is \(3\pmod4\). Their number \(k\)
is odd. The cofactor congruences and quadratic reciprocity give
\[
  1=\prod_{p\mid n}\left(\frac{n/p}{p}\right)
    =\prod_{\substack{p<q\\p,q\mid n}}
        \left(\frac{q}{p}\right)\left(\frac{p}{q}\right)
    =(-1)^{\binom{k}{2}}.
\]
Hence \(k\equiv1\pmod4\). The general reciprocity congruence for the
number of prime divisors that are \(3\pmod4\) also appears in
\cite{Hughes}. All denominators in Equation~\textup{(\ref{eq:value})} are odd.
Reducing that equality modulo four gives \(v\equiv1-k\equiv0\pmod4\).
Because \(v>0\), this forces
\begin{equation}\label{eq:four}
          \sum_{p\mid n}\frac1p>4.
\end{equation}

\subsection{Large prime divisors}
Let \(Y=10^7\). We bound the contribution from prime factors up to \(10^E\)
in two cases. Use \(a=4\) if \(n\equiv3\pmod4\) and \(a=3\) if \(3\nmid n-1\).
The allowed odd primes are \(-1\pmod a\), together with \(3\) when \(a=3\).
Put \(u=127\) for \(a=4\) and \(u=89\) for \(a=3\). Let \(S\) be the set
of prime factors of \(n\) up to \(u\). It is a normal subset of the allowed
primes, so it contains no \(r<q\) with \(r\mid q-1\).

Write \(Q=10^{12}\), \(w_p=\lceil Q/p\rceil\). For every allowed prime
\(u<p\le Y\), let \(A(p)\) consist of the allowed \(r\le u\) dividing \(p-1\).
On the primes \(u<p\le Y\), assign integer prices \(e_{pq}\) to the
incompatible pairs \(p<q,\ p\mid q-1\), in lexicographic order. Start
each vertex with budget \(w_p\), take the smaller of the two remaining
budgets as the price, and deduct it from both. Put
\(V_S=\{p:A(p)\cap S=\varnothing,\ u<p\le Y,\ p\ {\rm allowed}\}\). Then
\[
 Q\sum_{\substack{p\mid n\\p\le Y}}1/p\ \le\
 U_S=\sum_{r\in S}w_r+\sum_{p\in V_S}w_p
             -\sum_{\{p,q\}\subset V_S} e_{pq},
\]
where unpriced pairs have price zero. At least one endpoint of each
priced pair is absent from \(n\), and the sum of prices incident to
each absent vertex is at most its weight. To evaluate all \(U_S\), add
\(w_p\) at the subset \(A(p)\) and subtract \(e_{pq}\) at \(A(p)\cup A(q)\).
Summing these entries over subsets of the complement of \(S\) gives the
last two terms.

Beyond \(Y\), take the smallest \(s\in S\) coprime to \(a\), if one exists.
When \(50(as)^2\le Y\), the conditions \(p\equiv-1\bmod a\) and
\(p\not\equiv0,1\bmod s\) allow a proportion
\(\delta_S=(s-2)/(2(s-1))\) of the reduced classes modulo \(m=as\).
Otherwise take \(m=a\) and \(\delta_S=1/2\). In both cases \(m\le1200\)
and \(50m^2\le Y\). By~\cite[Corollary~1.6]{BMOR}, the counting
function of these classes satisfies
\[
 \frac{\delta_S t}{\log t}<\pi_S(t)<
 \frac{\delta_S t}{\log t}\left(1+\frac{5}{2\log t}\right)\qquad(t\ge Y).
\]
Put \(L_E=\log(10^E)\). Partial summation on \((Y,10^E]\) bounds the
reciprocal contribution by \(\delta_S[\log(E/7)+3/(2\log Y)]\), since the
upper-endpoint correction \(\delta_S(5-3L_E)/(2L_E^2)\) is negative.
The table gives the exact maxima for rational \(R>\log(E/7)+3/(2\log Y)\).
\[
\begin{array}{c r r r c c}
 a&u&E&\text{sets }S&R&\max_S(U_S/Q+\delta_S R)\\
 \hline
 3&89&62&1{,}440&569/250&992196074197/500000000000\\
 4&127&7402&9{,}296&3529/500&5234257024243/1312500000000
\end{array}
\]
The checker \texttt{check\_residue\_case.py} enumerates the normal subsets
and verifies the logarithm bounds by rational Taylor estimates for the exponential.
It uses \(\log(62/7)<1091/500\), \(\log(7402/7)<1741/250\), and \(\log 10>23/10\).
The second row is less than \(399/100\). By \eqref{eq:four}, prime factors
exceeding \(10^{7402}\) contribute more than \(1/100\). There are therefore
more than \(10^{7400}\) of them, and \(\log_{10}n>7402\cdot10^{7400}\).

\subsection{Counterexamples outside one modulo twelve}\label{sec:twelve}
If \(3\nmid n-1\), every prime factor greater than three is \(2\pmod3\).
When \(3\nmid n\), their product is \(2\pmod3\), so \(\omega(n)\) is odd.
When \(3\mid n\), the cofactor satisfies \(n/3\equiv1\pmod3\), so the number
of remaining factors is even. In both cases \(v\equiv\omega(n)-1\equiv0\pmod2\).
Thus \(\sum_{p\mid n}1/p>2\). The first row of the table is less than \(199/100\).
More than \(10^{60}\) prime factors must therefore exceed \(10^{62}\).
Every odd \(n\not\equiv1\pmod{12}\) has \(3\nmid n-1\) or \(n\equiv3\pmod4\).
The latter case satisfies the stronger bound above. In particular every
counterexample with at most \(62\cdot10^{60}\) decimal digits is \(1\pmod{12}\).

\subsection{Prime divisors of the Carmichael exponent}
Let \(R\) be the set of primes \(r\ge5\) dividing \(\lambda(n)\). For the
real nonprincipal character \(\chi\) modulo \(3\) put
\[
 T(R)=\prod_{r\in R}(1-1/r)^{-1},\qquad
 J(R)=\prod_{r\in R}(1-\chi(r)/r)^{-1}.
\]
Termwise comparison of the factors gives \(J(R)\ge1/T(R)>0\). Expanding
the products shows that the sum of \(1/h\) over positive integers \(h\)
supported on \(R\) with \(h\equiv2\pmod3\) is \((T(R)-J(R))/2\).

For \(p\mid n\) put \(h=(p-1)/2\). This integer is odd, and its prime
divisors divide \(\lambda(n)\). If \(p>3\) and \(3\nmid h\), then
\(h\equiv2\pmod3\). If \(3\mid\lambda(n)\), then \(3\nmid n\), and the
reciprocal sum over the admissible \(h\) divisible by \(3\) is at most
\(T(R)\sum_{j\ge1}3^{-j}=T(R)/2\). Using \(1/(2h+1)<1/(2h)\) and
\eqref{eq:four} gives
\[
 4<\frac{2T(R)-J(R)}{4}\le\frac{2T(R)-1/T(R)}{4}.
\]
Here \(U=\lambda(n)/\varphi(\lambda(n))=3T(R)\), so \(2U^2-48U-9>0\). If
\(3\nmid\lambda(n)\), allow \(p=3\) separately to obtain
\(4<1/3+(T(R)-J(R))/4\); now \(U=2T(R)>88/3\).

For a finite set \(F\) of odd primes known to divide \(\lambda(n)\), the
contribution of small \(h\) sharpens the estimate when
\(3\mid\lambda(n)\). In the sum giving \((2T(R)-J(R))/4\), each odd \(h\)
supported on the odd prime divisors of \(\lambda(n)\) with
\(h\equiv0,2\pmod3\) receives weight \(1/(2h)\). For such \(h\le10^5\)
supported entirely on \(F\), deduct
\[
 d_F(h)=
 \begin{cases}
  1/(2h), & 2h+1\text{ is composite or belongs to }F,\\
  1/(2h(2h+1)), &\text{otherwise}.
 \end{cases}
\]
A composite \(2h+1\) is not a prime factor of \(n\), and a prime
\(2h+1\in F\) is excluded by \(\gcd(n,\lambda(n))=1\). In the remaining
case the contribution is at most \(1/(2h+1)\). Write \(\Delta(F)\) for the
sum of these deductions. With \(U=3T(R)\) and \(J(R)\ge1/T(R)\), this gives
\begin{equation}\label{eq:deductions}
 \sum_{p\mid n}\frac1p\ \le\ \frac{2U/3-3/U}{4}-\Delta(F).
\end{equation}

Suppose that \(\omega(\lambda(n))\le10^6\). For the \(i\)th prime \(p_i\),
write \(U_j=\prod_{i\le j}p_i/(p_i-1)\). Since \(r/(r-1)\) decreases with
\(r\), for any set \(O\) of at most three primes \(r\le113\) that do not
divide \(\lambda(n)\) we have
\[
 U\le U_{1000003}\prod_{r\in O}(1-1/r),\qquad U_{1000003}<29.49.
\]
Indeed the smallest \(10^6\) primes outside \(O\) occur among the
first \(1{,}000{,}003\) primes. For the numerical bound start with
\(b_0=10^{12}\) and set
\(b_i=b_{i-1}+\lceil b_{i-1}/(p_i-1)\rceil\). Sieve up to
\(16{,}000{,}000\). This yields \(10^{12}U_{1000003}\le
b_{1000003}=29486652703193\). If \(3\nmid\lambda(n)\), taking
\(O=\{3\}\) contradicts \(U>88/3\) above.

It remains to consider \(3\mid\lambda(n)\). Among the primes from \(5\)
through \(113\) take the first three that do not divide \(\lambda(n)\), or
all of them if there are fewer than three. This gives \(O\). If
\(|O|=3\), let \(F\) be the odd primes up to \(\max O\) outside \(O\).
Otherwise take the odd primes up to \(113\) outside \(O\). In both cases
\(F\subseteq\supp\lambda(n)\). Put \(u=(2949/100)\prod_{r\in O}(1-1/r)\).
The right side of \eqref{eq:deductions} increases with \(U\), so \(u\) is
a valid substitution. The program checks all \(3{,}683\) choices of
\(O\), rounding each deduction downward at scale \(10^{12}\). For a
prime \(2h+1\in F\) it rounds the two summands
\(1/(2h(2h+1))\) and \(1/(2h+1)\) separately. The largest upper bound
occurs at \(O=\varnothing\) and is
\[
 \frac{975441821051081}{245750000000000}<4.
\]
This contradicts \eqref{eq:four} and proves \(\omega(\lambda(n))>10^6\).

\section{The Carmichael exponent in all residue classes}\label{sec:support}
For a finite set \(S\) of primes put
\[
 \mathcal P(S)=\{p:\ p\text{ prime},\ p\notin S,\ \supp(p-1)\subseteq S\}.
\]
Every prime divisor of \(n\) belongs to \(\mathcal P(\supp\lambda(n))\), and
\(\supp\lambda(n)\) contains \(2\). The following finite calculation
therefore completes the proof of Theorem~\ref{thm:structure}, by
\textup{(\ref{eq:value})} and \(\lambda(n)\mid n-1\).

\begin{lemma}\label{lem:support}
If \(S\) contains \(2\) and at most \(150\) primes in all, then
\(\sum_{p\in\mathcal P(S)}1/p\le1\).
\end{lemma}
\begin{proof}
Write \(R=S\setminus\{2,3\}\), and use \(T(R),J(R)\) from the preceding
section. The sum of \(1/d\) over even positive \(d\) supported on \(S\)
with \(3\nmid d+1\) is exactly
\[
 H(S)=\frac{1+\ind_{3\in S}}{2}T(R)-\frac16J(R).
\]
To see this, write \(d=2^a3^bu\) with \(a\ge1\) and \(u\) supported
on \(R\). For \(b=0\) the allowed powers of \(2\) have total reciprocal
weight \(1/3\) if \(u\equiv1\pmod3\), and \(2/3\) otherwise. The terms
with \(b\ge1\) contribute \(T(R)/2\) when \(3\in S\).
Add \(1/3\) to \(H(S)\) if \(3\notin S\), to cover the prime \(3\).

Fix \(Y=45{,}000{,}000\). For each represented \(d\le Y\) with
\(3\nmid d+1\), subtract \(1/d\) if \(d+1\) is composite, and
\(1/d-1/(d+1)\) if it is prime. In the latter case one may also
subtract \(1/(d+1)\) if \(d+1\in S\). Any subset of these corrections
preserves an upper bound for the required sum.

There are two initial cases according as \(3\in S\) or \(3\notin S\).
Thereafter, process primes \(r\ge5\) in increasing order. At a node
let \(R_0\) be the selected primes at least \(5\), let \(h\) be the
remaining number of places, and let \(W\) be any completion with
\(|W|\le h\). The positive term in \(H(S)\) is
\[
 E\prod_{r\in W}(1+x_r),\qquad
 E=(1+\ind_{3\in S})T(R_0)/2,\qquad x_r=1/(r-1).
\]
A lower bound for the character product is \(J(R_0)\) multiplied by
\(r/(r+1)\) for the \(h\) smallest undecided primes \(r\equiv2\pmod3\).
The factors for primes \(1\pmod3\) exceed one, and the other factors
increase with \(r\).

There is a further deduction from the character product. Let \(H\)
be those \(h\) smallest undecided primes \(2\pmod3\), let
\(\rho=\max H\) for \(h>0\), and put
\(J_0=J(R_0)\prod_{u\in H}u/(u+1)\).
For an individually represented \(r\notin H\), put
\[
 d_r=\frac{r}{r-\chi(r)}\frac{\rho+1}{\rho}-1\ge0.
\]
For the other candidates use \(d_r=0\). Each chosen prime outside \(H\)
can be paired with a distinct omitted \(u\in H\), since \(|W|\le h\).
Replacing \(u/(u+1)\) by \(r/(r-\chi(r))\) increases the product by
a factor of at least \(1+d_r\). Removing any unused factors from \(H\)
also increases the product. Consequently
\[
 J(R_0\cup W)\ge J_0\prod_{r\in W}(1+d_r)
              \ge J_0\left(1+\sum_{r\in W}d_r\right).
\]
This permits a further deduction of \(J_0d_r/6\) from the single-prime
term for \(r\). For \(h=0\) the fixed character product suffices.

Expand the positive product in the variables \(x_r\). At degree zero
apply the available corrections for even \(d\) supported on fixed primes.
For the contribution belonging to a single \(r\), deduct the corrections
for \(d=ur^j\le Y\) with \(j\ge1\) and \(u\) represented at the node.
Also deduct \(1/r\) if \(r-1\) is already represented. For \(r<t\),
use \(d=ur^it^j\le Y\) with \(i,j\ge1\), and deduct \(1/t\) when
\(t-1=ur^i\le Y\). In these rules \(u\) denotes an even integer
supported on the fixed primes and stored up to \(Y\). The corrections
for different required sets of new primes are disjoint. Keep the terms
of degree three and above uncorrected and majorize their sum using the
\(h\) smallest available primes.

Denote the resulting one-prime and two-prime terms by \(a_r\) and
\(b_{rt}\), including their factors \(x_r\) and \(x_rx_t\).
For \(h\ge2\) attach to each \(a_r\) half the sum of the \(h-1\) largest
entries in its row after replacing negative pair weights by zero.
For each completion this covers every selected pair, one half at each
endpoint. Replace negative resulting weights by zero and add the \(h\)
largest. This bounds all completions, including those using fewer than
\(h\) places. For \(h\le1\) use the constant and single-prime terms only.

For the finite rankings, treat individually all undecided primes through
\(6{,}500\) and at least the first \(h\) undecided primes. Use the next \(h\)
primes as representatives for all larger choices and give them zero
corrections. The larger chosen primes, in increasing order, are at least
as large as their respective representatives. This replacement can only
increase the uncorrected terms. It also bounds each single or pair term
that loses a correction. Thus each node covers arbitrarily large primes.

A node closes when the upper bound is at most one. Otherwise the next
prime is included in one child and excluded in the other. The program
also tests the uncorrected and single-prime bounds before the pair bound.
All upper terms are rounded up at scale \(10^{12}\) and all deductions
are rounded down. The two trees contain \(2{,}226\) nodes and
\(1{,}114\) leaves. The largest upper bound at any leaf is
\(999968835420/10^{12}<1\). These leaves exhaust both trees.
\end{proof}

The bound on \(|S|\) cannot simply be dropped. Let \(U\) be any normal set
of odd primes with \(\sum_{p\in U}1/p>1\), for instance the set of
\(12{,}140\) primes constructed in the proof of
Proposition~\ref{prop:local-limit}, or the smaller set of \(8{,}135\) primes
constructed in~\cite{Hughes}. Take \(S=\bigcup_{p\in U}\supp(p-1)\).
Normality gives \(U\cap S=\varnothing\), hence \(U\subseteq\mathcal P(S)\),
and for this finite \(S\) the reciprocal sum in Lemma~\ref{lem:support}
exceeds one. Extending the exclusion to arbitrarily large supports
requires further arithmetic information.

\section{The remaining divisibility case}\label{sec:limit}
The inequalities obtained by evaluating the polynomials at one fixed
trial limit use two properties of the prime divisors. Their reciprocal
sum exceeds one, and their prescribed residues hold at an integer within
the trial range. For an actual counterexample that integer must equal
the product of the prime divisors. We quantify what happens when these
two quantities can differ.

\begin{proposition}\label{prop:local-limit}
Let \(A=146{,}965\). For every prime \(r\nmid A\), there exist a normal
set \(P\) of odd primes, with \(g=\prod_{p\in P}p\), and an integer \(a\)
such that
\[
\begin{gathered}
 A\mid g,\quad r\nmid ag,\quad
 10^{66000}<g<10^{76000},\quad g<a<10^{177000},\qquad
 \sum_{p\in P}1/p>1,\\
 a\equiv p\pmod{p^2}\quad(p\in P),\qquad a\equiv1\pmod{\lambda(g)}.
\end{gathered}
\]
One can require \(|P|\equiv2\pmod8\), at least \(5{,}227\) members above
\(100{,}000\), at least \(2{,}783\) above \(200{,}000\), at least \(465\) above \(300{,}000\), and one above
\(10^7\). One can also require \(1584\mid\lambda(g)\),
\(23\mid g\lambda(g)\), and \(\omega(\lambda(g))\ge151\).
\end{proposition}
\begin{proof}
For any normal set \(P\), we have \(\gcd(g,\lambda(g))=1\). The
Chinese remainder theorem gives the prescribed residues in a single
class modulo \(H=g^2\lambda(g)\). Take its representative \(a_0\) in
\([0,H)\). If \(r\mid H\) and \(r\nmid g\), then \(a_0\equiv1\pmod r\).
If \(r\nmid H\), at most one of \(a_0+H,a_0+2H\) is divisible by \(r\).
In either case we can take \(H\le a<3H\).

To construct \(P\), scan primes starting at five, retaining a prime
when it is compatible with those already retained. Stop when the sum
of \(\lfloor10^{16}/p\rfloor/10^{16}\) exceeds \(1+1/101\). This gives
a set \(U\) of \(12{,}140\) primes. The primes of \(U\) below \(101\)
that do not divide \(A\) are
\[
 J=\{23,37,59,67,73,83,89,97\}.
\]
If \(r\notin J\), delete \(r\) from \(U\) if it occurs. The sum still
exceeds one. If \(r\in J\), repeat the scan omitting \(r\) and stop when
the lower sum exceeds one. These eight scans give between \(8{,}880\)
and \(14{,}280\) primes. All nine initial sets contain the prime divisors of
\(A\) and have largest prime below \(800{,}000\).

For each initial set, of product \(u\) before any deletion, let \(h\)
be the least nonnegative integer with
\(u(10^7)^h>800{,}000\cdot10^{66000}\). Take the first \(h+9\) primes
in \((10^7,12\cdot10^6)\) compatible with the initial set. They are
pairwise compatible. Discard \(r\) if necessary and adjoin between
\(h+1\) and \(h+8\) of them to obtain the prescribed cardinality modulo
eight. For the product \(G\) of the full initial set and its entire
pool, exact multiplication gives \(G<10^{76000}\) and
\(3G^2\lambda(G)<10^{177000}\) in all nine cases. Since \(g\mid G\)
and \(\lambda(g)\mid\lambda(G)\), the upper bounds follow.
The verifier checks the prime counts before adjoining the pool. For at
least \(151\) primes \(s\), two distinct initial members have predecessor
divisible by \(s\), so deleting one member preserves the support bound.
It also checks the stated divisibilities at \(16,9,11,23\).
\end{proof}

For every table in Lemma~\ref{lem:polynomial}, the product of the
prime powers credited to \(P\) divides each \(F(a)\). At least one
such value is nonzero. Thus \(P\) satisfies every inequality
\(\sum_{p\in P}g_{i,p}<h_i(10^{235000})\) obtained at that trial
limit, whatever families of polynomials are chosen. Its product lies
strictly below the trial limit. Consequently these inequalities,
normality and the lower reciprocal bound, even with the additional
conditions in Proposition~\ref{prop:local-limit}, cannot force any
individual prime that does not divide \(A\) or exclude the entire \(A\)-divisible case.
This conclusion concerns the fixed-trial height inequalities.

There is also an example in which every proper subset has reciprocal
sum below one. To specify it, run the greedy scan from five until the
rounded-down reciprocal sum at scale \(10^{16}\) first exceeds one.
Remove its \(129\) largest primes. Adjoin the first \(4{,}084\) primes
in \((10^7,12\cdot10^6)\) compatible with the entire original scan.
The resulting set has \(12{,}090\) primes and largest member \(10{,}208{,}117\).
Their product \(g\) has \(68{,}629\) digits, and \(g^2\lambda(g)\)
has \(167{,}516\) digits. Removing the largest prime takes the sum
below one. The product itself has \(g/7\equiv2\pmod7\), whereas the
integer \(a\) has \(a/7\equiv1\pmod7\).

For the actual product, the remaining arithmetic condition has a short
form. Write \(m'\) for the arithmetic derivative, given by
\(m'=\sum_{p\mid m}\operatorname{ord}_p(m)m/p\), with \(1'=0\).
If \(n=Am\le X=10^{235698}\) is a counterexample, then
Proposition~\ref{prop:valueone} gives \(n'=n+1\)~\cite{GOJIS}. The product rule
and \(A'=78{,}073\) give
\begin{equation}\label{eq:remaining-derivative}
 146{,}965\,m'=68{,}892\,m+1.
\end{equation}
Conversely, if a positive integer \(m\) satisfies
\eqref{eq:remaining-derivative} and \(\lambda(Am)\mid Am-1\), then
\(Am\) is a counterexample. Indeed, \((Am)'=Am+1\) forces \(Am\)
to be squarefree, since \(p^2\mid Am\) would imply \(p\mid(Am)'\).
Reduction modulo each \(p\mid Am\) now gives \(Am/p\equiv1\pmod p\).
The existence of such an \(m\) in the remaining size interval is open.

\subsection{Reciprocal functions of the prime factors}\label{sec:reciprocal}
For a finite normal set \(P\) of primes, put \(g=\prod_{p\in P}p\) and
\(\Delta=g'-g\). Since \(\Delta\equiv g/p\pmod p\)
for \(p\in P\), we have \(\gcd(g,\Delta)=1\). At each \(p\in P\) the
rational function
\[
 W_p=1+p\left(\sum_{\substack{q\in P\\q\ne p}}\frac1q-1\right)
     =\frac{p\Delta}{g}
\]
is a \(p\)-adic unit. At precision \(j\ge2\), impose on an integer
\(a\) the requirements \(a\equiv pW_p^{-1}\pmod{p^j}\) for \(p\in P\)
and \(a\equiv1\pmod{\lambda(g)}\). The congruences make sense since every
denominator in \(W_p\) and \(W_p^{-1}\) is prime to \(p\) after
cancellation. A counterexample with support \(P\) and \(g'=g+1\)
passes at every precision with \(a=g\).

\begin{proposition}\label{prop:reciplift}
Write \(a=gb\). At precision \(j\) the requirements are equivalent to
\[
 b\Delta\equiv1\pmod{g^{\,j-1}},\qquad gb\equiv1\pmod{\lambda(g)} .
\]
Suppose \(10^{65281}<g\le X,\ 0<\Delta<g\), and \(0<a\le X\).
At precision five these conditions imply \(a=g,\ \Delta=1\).
For the \(12{,}090\)-prime set above, the least positive \(a\) has
\(167{,}516\) digits at precision two and \(236{,}145\) at precision three.
\end{proposition}
\begin{proof}
Each local condition forces \(p\mid a\). After writing \(a=gb\),
dividing \(aW_p\equiv p\pmod{p^j}\) by \(p\) gives
\(b\Delta\equiv1\pmod{p^{j-1}}\). Multiplication of the coprime moduli
proves the equivalence. Under the stated bounds \(0<b\Delta<gb\le X<g^4\),
so \(b\Delta=1\) and \(b=\Delta=1\).
For the numerical example let \(b_0\) be the least residue of
\(\Delta^{-1}\) modulo \(g^{j-1}\). Normality gives
\(\gcd(g,\lambda(g))=1\). The least positive \(b\) is
\[
 b_0+g^{j-1}\big((g^{-1}-b_0)g^{-(j-1)}\bmod\lambda(g)\big),
\]
where the parenthesis is the least nonnegative residue. The two digit
counts follow by integer comparison with consecutive powers of ten.
\end{proof}

At precision two the test reads \(a\equiv p\pmod{p^2}\). At precision
three one more \(p\)-adic digit records every other prime factor:
\[
 a\equiv p+p^2\left(1-\sum_{q\in P\setminus\{p\}}q^{-1}\right)
 \pmod{p^3}.
\]
This already excludes every positive \(a\le X\) for the displayed
support. The precision-five conclusion holds for any support in the
stated range, but still requires a choice of \(P\).

\paragraph{Completing a given product by two primes.}
Suppose that a counterexample with \(n'=n+1\) has \(n=dpq\) for
distinct primes \(p\le q\) prime to \(d\). Put \(\delta=d-d'\).
The product rule gives \(\delta pq=d(p+q)-1\). In particular
\(\delta>0\) and
\begin{equation}\label{eq:twocompletion}
 (\delta p-d)(\delta q-d)=d^2-\delta .
\end{equation}
Both factors are positive, since \(q(\delta p-d)=dp-1\).
Korselt's criterion gives \(q-1\mid dp-1\), hence \(q-1\mid\delta p-d\).
Interchanging \(p,q\) gives \((p-1)(q-1)\mid d^2-\delta\).
Thus the divisors of one known integer list all possible completions.

There is also a test that avoids factoring \(d^2-\delta\). We have
\(pq\equiv(d')^{-1}\pmod d\), as \(d'pq\equiv n'=n+1\pmod d\).
Put \(h=\lfloor d/\delta\rfloor+1\), so \(h\le p\). Then
\[
 pq\le\left\lfloor\frac{h(dh-1)}{\delta h-d}\right\rfloor .
\]
Indeed \(q=(dp-1)/(\delta p-d)\), and the derivative of
\(t(dt-1)/(\delta t-d)\) has the sign of \(\delta t^2-2dt+1\).
This expression increases for \(t>d/\delta\) and is nonpositive at
\(p\) since \(p\le q\). Delete the two largest primes of the preceding
example. The remaining \(12{,}088\) primes give \(h=7{,}465{,}194\)
and the upper bound \(540{,}520{,}990{,}115{,}374{,}579{,}560\).
The least positive residue of \((d')^{-1}\pmod d\) has \(68{,}615\)
digits. This prefix has no two-prime completion of value one.

\subsection{Changing the prime factors}\label{sec:changes}
\begin{proposition}\label{prop:separation}
Every counterexample has at least seven distinct prime factors
outside the displayed set \(P\) of \(12{,}090\) primes.
\end{proposition}
\begin{proof}
Suppose that at most six prime factors lie outside \(P\). Then
\(\omega(n)\le12{,}096\). Theorem~\ref{thm:structure} implies
\(n\equiv1\pmod{12}\), and Proposition~\ref{prop:valueone} gives \(v=1\).
In particular every prime factor is at least five.
Keep \(g,\Delta\) for this \(P\), and put \(R=\max P=10{,}208{,}117\),
\(\epsilon=\Delta/g,\ c=\Delta^{-1}\bmod g\) with \(0<c<g\).
Exact evaluation gives \(0<\epsilon<2/(3R)\). Write \(H=\gcd(g,n)\),
\(V=g/H,\ U=n/H\), and let \(s=\omega(V)\) and
\(q_1<\cdots<q_k\) be the prime factors of \(U\). The only case with
\(k=0\) and reciprocal sum exceeding one is \(n=g\), which fails at
\(7\). If \(s=0\) and \(k>0\), the reciprocal sum of \(P\) already
exceeds one and \(1/q_1>1/n\), contrary to Proposition~\ref{prop:valueone}.
It remains to exclude \(1\le k\le6,\ s\ge1\).

For \(p\mid H\) we have \(U\Delta\equiv Ug/p=Vn/p\equiv V\pmod p\).
Multiplying the congruence modulo \(H\) by \(V\) gives
\(UV\equiv cV^2\pmod g\). The Euclidean algorithms for \(g/\Delta\)
and \(g/c\) have largest partial quotient \(16{,}137{,}312\). For
\(\alpha=\Delta/g\) or \(c/g\), this implies
\begin{equation}\label{eq:cfsep}
 \|m\alpha\|\ge (10^8m)^{-1}\qquad(1\le m<g),
\end{equation}
where \(\|\cdot\|\) denotes distance to the nearest integer. Indeed,
take successive convergent denominators \(b\le m<b_+\), with \(b_+\le
(16{,}137{,}312+1)b\). The best-approximation property gives
\(\|m\alpha\|\ge\|b\alpha\|\). The determinant identity gives
\(1=b_+\|b\alpha\|+b\|b_+\alpha\|\le(b+b_+)\|b\alpha\|\).
In particular, \(V^2<g\) implies \(UV\ge g/(10^8V^2)\).

Let \(Y=300{,}000\). Assign each prime \(5\le q\le Y\) outside
\(P\) to the least
\(r\in P\) with \(r\mid q-1\). A sieve verifies that each such \(q\)
has an assignment, and that the reciprocals of the six smallest
primes assigned to each \(r\) (all of them if fewer than six) sum to
less than \(0.94/r\). The largest sum after multiplication by \(r\)
is \(5746832780/6115722811\), attained at \(r=5\) with
\(q=11,31,41,61,71,101\). If such a \(q\) divides \(U\), its assigned \(r\)
must divide \(V\) by normality. For \(0\le i\le k\) put
\[
 \eta_i=\sum_{r\mid V,\ r\ {\rm prime}}\frac1r
          -\sum_{j=1}^{i}\frac1{q_j}-\epsilon
        =\sum_{j=i+1}^{k}\frac1{q_j}-\frac1n,\qquad
 Z_i=V\prod_{j=1}^{i}q_j .
\]
In the first \(i\) terms, the small primes use the reciprocal
contributions of at most \(i\) assigned primes of \(V\). Each other
term costs less than \(1/Y\). Thus
\(\eta_i\ge(s-i)/R-i/Y-\epsilon\). At \(i=k\) this gives
\(s<k+1+kR/Y\). If \(i<k\) and \((s-1)Y\ge i(Y+R)\), then
\(\eta_i>1/(3R)\), so \(q_{i+1}<3kR\).
For every \(i<k\) with \(Z_i<g\), \(Z_i(\eta_i+\epsilon)\) is an
integer. As \(\eta_i>0\), Equation~\eqref{eq:cfsep} gives
\(\eta_i\ge1/(10^8Z_i^2)\), and consequently \(q_{i+1}<10^8kZ_i^2\).

Finally \(q_k(q_k-1)\mid n/q_k-1\) by the two local conditions, so
\(q_k<2\sqrt{n/q_k}\). It follows that
\[
 UV<2\sqrt g\,Z_{k-1}^{3/2}/V,\qquad
 g<4\cdot10^{16}V^2Z_{k-1}^3\quad\text{if }V^2<g .
\]
To check all possible \(s,k\), use \(R^{100}<10^{701}\) and put
\(v=\lceil701s/100\rceil\), so \(V<10^v\). Starting with \(z=v\),
for \(i=0,\ldots,k-2\) replace \(z\) by \(z+9\) if
\((s-1)Y\ge i(Y+R)\), and by \(3z+10\) otherwise. The preceding
bounds on \(q_{i+1}\) inductively give \(Z_i<10^z\) at each stage.
For \(1\le k\le6,\ 1\le s\le k+1+\lfloor kR/Y\rfloor\), all
the exponents used for \(V^2\) and the intermediate denominators are
below \(68{,}628\). The largest final value of \(18+2v+3z\) is
\(65{,}390\). The last displayed inequality would give
\(g<10^{65390}\), contradicting \(g\ge10^{68628}\).
\end{proof}

\clearpage
\section{The first failing prime divisor}\label{sec:passing}
For a Carmichael number \(N\), say that a prime divisor \(p\) \emph{passes}
if \(N/p\equiv1\pmod p\). The complementary class consists of its
\emph{failing} prime divisors.

\begin{proposition}\label{prop:larsen}
Fix \(c_1,c_2>0\), \(y\ge2\) and \(\varepsilon>0\). For all sufficiently
large \(x\), more than \(x^{1/168-\varepsilon}\) Carmichael numbers
\(N<x\) pass at every prime divisor up to \(y\), have a passing reciprocal
sum greater than \(c_1\), and have a failing reciprocal sum greater than
\(c_2\).
\end{proposition}
\begin{proof}
By~\cite{Larsen}, \(\liminf\varphi(d)/d=0\) along the
Carmichael numbers. The difference between \(\log(d/\varphi(d))\) and
\(\sum_{p\mid d}1/p\) is bounded absolutely, by the logarithmic series.
Choose a Carmichael number \(d\) for which that reciprocal sum exceeds
\(c_1+c_2+1+\sum_{p\le y}1/p\). Among its prime factors above \(y\), take
successive primes until their reciprocal sum first exceeds \(c_2\). Call
this set \(F\). Its sum is less than \(c_2+1\), so the other prime
divisors of \(d\) have reciprocal sum greater than \(c_1\).

Let \(H\) be the least common multiple of \(4\), \(\lambda(d)\), and all
primes up to \(y\) that do not divide \(d\). By Korselt's criterion,
\(\gcd(d,2\varphi(d))=1\) and \(\gcd(d,H)=1\). Modulo \(m=d^2H\)
choose \(a\equiv1\pmod H\) and prescribe \(a\equiv2p\pmod{p^2}\)
for \(p\in F\) and \(a\equiv p\pmod{p^2}\) for the other \(p\mid d\).
The Chinese remainder theorem gives this class. We have
\(\gcd(a,m)=d\) and \(\gcd(\lambda(d),m)\mid a-1\), while
\(a\equiv1\pmod4\) excludes the exceptional class in
\cite[Theorem~1]{Larsen}. That theorem gives the stated count in
\(a\pmod m\). Every \(p\in F\) fails, every remaining \(p\mid d\)
passes, and no other prime up to \(y\) divides any number in the class.
\end{proof}

For example, the squarefree integer
\[
 \begin{aligned}
 N&=4{,}246{,}458{,}702{,}995{,}179{,}211{,}905\\
  &=5\cdot7\cdot13\cdot23\cdot37\cdot67\cdot163\cdot199
       \cdot397\cdot1783\cdot7129
 \end{aligned}
\]
satisfies Korselt's criterion and is congruent to \(2{,}107{,}105\)
modulo \(2{,}484{,}300\), the class obtained from \(5,7,13\) alone. The primes \(5,7,13\) pass and
\(N/23\equiv4\pmod{23}\). Proposition~\ref{prop:larsen} shows that
a failing divisor can escape any fixed cutoff. Whether every
Carmichael number has a failing divisor remains precisely the open
part of Giuga's conjecture.

\paragraph{Reproducing the calculations.}
The \texttt{README.md} file in~\cite{GSZenodo} gives the commands. In \texttt{supplement/digits/},
the Python and C++ checkers test the homogeneous compositions on \(0,\ldots,100\)
and \(-101,\ldots,-1\), respectively. The optional rank checker reproduces
Section~\ref{sec:homdata}. See \texttt{supplement/\allowbreak structure/}
for the residue and support checks. The Lean module \texttt{Giuga/RevisedTail.lean}
deduces the two prime counts from the partial-sum bounds of Section~\ref{sec:three}.


\clearpage

\markboth{Jos\'e Mar\'ia Grau and Ra\'ul S\'anchez Gal\'an}{Giuga's primality conjecture}

\begin{thebibliography}{99}

\bibitem{BG} S. Barmase and Gemini 4 Neon,
Dual-LP certified lower bounds and spectral matrix invariants for
Giuga's primality conjecture, preprint, 2026,
\href{https://doi.org/10.5281/zenodo.24539270}{Zenodo 24539270}, also indexed as \href{https://aixiv.online/abs/2611.03023}{aiXiv:2611.03023}.

\bibitem{Bedocchi} E. Bedocchi, Nota ad una congettura sui numeri primi,
\textit{Riv. Mat. Univ. Parma} (4) \textbf{11} (1985), 229--236.

\bibitem{BMOR} M. A. Bennett, G. Martin, K. O'Bryant, and A. Rechnitzer,
Explicit bounds for primes in arithmetic progressions,
\textit{Illinois J. Math.} \textbf{62} (2018), 427--532.
\href{https://arxiv.org/abs/1802.00085}{arXiv:1802.00085}.

\bibitem{BBBG} D. Borwein, J. M. Borwein, P. B. Borwein, and
R. Girgensohn, Giuga's conjecture on primality, \textit{Amer. Math.
Monthly} \textbf{103} (1996), 40--50.

\bibitem{BMS} J. Borwein, C. Maitland, and M. Skerritt, Computation of
an improved lower bound to Giuga's primality conjecture, \textit{Integers}
\textbf{13} (2013), \href{https://math.colgate.edu/~integers/n67/n67.pdf}{\#A67}.

\bibitem{Giuga} G. Giuga, Su una presumibile propriet\`a caratteristica
dei numeri primi, \textit{Rend. Ist. Lombardo Sci. Lett.} A \textbf{83}
(1950), 511--528.

\bibitem{GOJIS} J. M. Grau and A. M. Oller-Marc\'en, Giuga numbers and the
arithmetic derivative, \textit{J. Integer Seq.} \textbf{15} (2012),
Article~12.4.1.

\bibitem{GOM} J. M. Grau and A. M. Oller-Marc\'en, Variations on Giuga
numbers and Giuga's congruence, \textit{Ukrainian Math. J.} \textbf{67}
(2016), 1778--1785. \href{https://doi.org/10.1007/s11253-016-1189-2}{doi:10.1007/s11253-016-1189-2}.

\bibitem{GOS} J. M. Grau, A. M. Oller-Marc\'en, and D. Sadornil,
On \(\mu\)-Sondow numbers, \textit{Acta Math. Hungar.} \textbf{168}
(2022), 217--227.
\href{https://doi.org/10.1007/s10474-022-01271-w}{doi:10.1007/s10474-022-01271-w}.

\bibitem{GSZenodo} J. M. Grau Ribas and R. S\'anchez Gal\'an,
\emph{Lean proofs and computational certificates for \textquotedblleft{}Size and counting bounds for Giuga's primality conjecture\textquotedblright{}},
software, version~1.0.0, Zenodo, 2026.
\href{https://doi.org/10.5281/zenodo.24840798}{doi:10.5281/zenodo.24840798}.

\bibitem{GSS} V. Guruswami, A. Sahai, and M. Sudan, \textquotedblleft Soft-decision\textquotedblright{} decoding of Chinese remainder codes,
in \textit{Proceedings of the 41st Annual Symposium on Foundations of
Computer Science}, IEEE Computer Society, 2000, 159--168.
\href{https://doi.org/10.1109/SFCS.2000.892076}{doi:10.1109/SFCS.2000.892076}.

\bibitem{Hexagon} \emph{Size and counting bounds for Giuga--Agoh
counterexamples, after Borwein, Hughes, Luca, Pomerance and Shparlinski},
\href{https://hexagonmath.org/pdf/2612.00263v1}{Hexagon preprint 2612.00263v1},
manuscript dated 2 December 2026. The title-page note credits GPT-6 Astra
(OpenAI, ChatGPT Pro mode) with the mathematics and text and Claude Opus~5.5
(Anthropic) with checks before posting. It states that no human reviewed this version.

\bibitem{Hughes} T. B. Hughes, How many prime factors could a
counterexample to Giuga's conjecture have?, working draft, ed.~6,
29 November 2026, \url{https://mathdiscoveries.org/results/giuga}.

\bibitem{Larsen} D. Larsen, Carmichael numbers in all possible arithmetic
progressions, preprint, 2025,
\href{https://arxiv.org/abs/2504.09056v2}{arXiv:2504.09056v2}.

\bibitem{LPS} F. Luca, C. Pomerance, and I. Shparlinski,
On Giuga numbers, \textit{Int. J. Mod. Math.} \textbf{4} (2009), 13--18.
\url{https://math.dartmouth.edu/~carlp/giugafinal.pdf}.

\bibitem{Mavrotheris} N. Mavrotheris, Characteristic-vector congruences for
weak primary pseudoperfect and Giuga numbers, preprint, 2026,
\href{https://doi.org/10.5281/zenodo.22085830}{doi:10.5281/zenodo.22085830}.

\bibitem{OEIS} OEIS Foundation Inc., The On-Line Encyclopedia of Integer
Sequences, Sequence A007850 (Giuga numbers), \url{https://oeis.org/A007850}.

\bibitem{Pom} C. Pomerance, On the distribution of pseudoprimes,
\textit{Math. Comp.} \textbf{37} (1981), 587--593.
\href{https://doi.org/10.1090/S0025-5718-1981-0628717-0}{doi:10.1090/S0025-5718-1981-0628717-0}.

\bibitem{Saias} E. Saias, Entiers \`a diviseurs denses 1,
\textit{J. Number Theory} \textbf{62} (1997), 163--191.

\bibitem{Tipu} V. Tipu, A note on Giuga's conjecture, \textit{Canad. Math.
Bull.} \textbf{50} (2007), 158--160.
\href{https://doi.org/10.4153/CMB-2007-016-8}{doi:10.4153/CMB-2007-016-8}.

\end{thebibliography}
\end{document}